\documentclass[12pt, a4paper]{amsart}
\usepackage{amsmath,amssymb}
\usepackage{a4wide}
\usepackage[textwidth=150mm,textheight=230mm,hcentering,marginparwidth=23mm,marginparsep=5mm]{geometry}

\usepackage{caption}

\usepackage[dvipsnames,table]{xcolor}
\usepackage{tikz,booktabs,array,longtable}
\usetikzlibrary{arrows.meta}

\usepackage[hang,flushmargin]{footmisc}

\usepackage[hidelinks]{hyperref}

\makeatletter
\@mparswitchfalse
\makeatother
\normalmarginpar

\newtheorem{theorem}{Theorem}
\newtheorem{lemma}[theorem]{Lemma}
\newtheorem{proposition}[theorem]{Proposition}
\newtheorem{corollary}[theorem]{Corollary}
\newtheorem{question}[theorem]{Question}
\theoremstyle{remark}
\newtheorem{remark}[theorem]{Remark}

\DeclareMathAlphabet{\mathsc}{OT1}{cmr}{m}{sc}

\newcommand\dd{\mathord{\text{-}}}
\newcommand\cls{\mathcal S}
\newcommand\clsn{\mathcal S_n}
\newcommand\cld{\mathcal D}
\newcommand\cldd{\mathcal{D}_d}

\DeclareMathOperator{\baj}{\mathsf{baj}}
\DeclareMathOperator{\des}{\mathsf{des}}
\DeclareMathOperator{\asc}{\mathsf{asc}}
\DeclareMathOperator{\inv}{\mathsc{inv}}
\DeclareMathOperator{\maj}{\mathsc{maj}}
\DeclareMathOperator{\mak}{\mathsc{mak}}
\DeclareMathOperator{\comaj}{\mathsf{co}\mathsc{maj}}
\DeclareMathOperator{\dagstat}{\mathsf{dag}}

\newcommand\source{\mathsf{s}}

\newcommand\sink{\mathsf{t}}

\title[Mahonian pattern functions]{Mahonian pattern functions, nonnegative and integral representations}
\author{Eric Babson}
\address{Department of Mathematics, University of California, Davis, USA}
\email{ekbabson@ucdavis.edu}
\author{Einar Steingr\'imsson}
\address{Department of Mathematics and Statistics, University of Strathclyde, Glasgow, UK}
\email{einar@alum.mit.edu}
\date{}

\begin{document}
\begin{abstract}
  We study representations of Mahonian permutation statistics as real linear
  combinations of vincular patterns. We show that every Mahonian function having
  a nonnegative real open $d$-expression has a nonnegative integral open
  $d$-expression, where open patterns can begin and end anywhere in a
  permutation. Thus the fourteen 3-functions in the original classification
  in~\cite{bsgp} exhaust the Mahonian functions having a nonnegative real open
  $3$-expression, up to reversal and complementation of patterns. We also give
  Mahonian $3$-functions having no nonnegative open expression of any
  length. Even when anchored patterns, whose occurrences must use prescribed
  endpoints, are allowed, some require length four to obtain a nonnegative
  expression.

  For the family consisting of the number of descents plus a real combination of
  the twelve open one-dash $3$-patterns, an exhaustive search and proofs for
  every survivor show that Mahonicity is equivalent to having the Mahonian
  distribution through length five.  There are exactly 65 such functions. When
  anchored patterns are allowed, 53 have nonnegative integral $3$-expressions,
  and the remaining twelve have nonnegative integral $4$-expressions but no
  nonnegative real $3$-expressions.
  Both the testing bound five and the representation bound four are
  sharp. We also report on a search for nonnegative open $4$-expressions and
  pose several questions about nonnegative representations and finite Mahonicity
  tests.
\end{abstract}
\maketitle
\thispagestyle{empty}

\section{Introduction and preliminaries}

Permutation statistics expressed as linear combinations of vincular patterns
were studied in~\cite{bsgp}. The proof of its main theorem asserted, without
justification, that the coefficients of a Mahonian pattern function must be
positive integers. The separate corrigendum~\cite{corrigendum} adds the
required hypothesis and records the corrections to that paper. Here we study
what happens when coefficients are allowed to be arbitrary real numbers, and
when endpoint requirements or longer patterns may be used to obtain
nonnegative expressions.

In what follows we use the terminology in~\cite{bsgp}, except that we write
$(21\dd3)$ for the pattern denoted $(ba\dd c)$ there, and likewise for other
patterns. By an $n$-permutation we mean a permutation of length $n$, taken here
to be a permutation of $[n]:=\{1,2,\ldots,n\}$. We denote the set of these
permutations by $\clsn$.  A function is Mahonian if, for every $n$, its
distribution of values on $\clsn$ is the same as that of the number of
inversions, which is counted by the pattern $(2\dd1)$. A descent of $\tau$ is a
position $i$ with $\tau_i>\tau_{i+1}$, and an ascent is an $i$ such that
$\tau_i<\tau_{i+1}$. We write $\des$ for the number of descents and $\asc$ for
the number of ascents, which are counted by $(21)$ and $(12)$, respectively, and
$\maj$ for the major index, the sum of the descent positions.  A pair of
statistics is Euler--Mahonian if it has the same joint distribution as
$(\des,\maj)$ on $\clsn$ for every $n$.

In an occurrence of a pattern $\pi$ in a permutation $\tau$, the letters of the
occurrence appear in the same order of size as in $\pi$. Letters not separated
by a dash must occupy adjacent positions in $\tau$. A dash removes this
requirement, but still allows adjacent positions. A pattern written with
ordinary parentheses at both ends, $(\cdots)$, is called \emph{open}. Its
occurrences may begin and end anywhere in a permutation. To prescribe that an
occurrence of a pattern must start with the first letter of a permutation, or
end with its last letter, we replace the corresponding parenthesis by a square
bracket, as in the original paper, so that ordinary parentheses around a pattern
indicate that it begins and ends with a dash that isn't shown. Thus $[2\dd1)$
counts inversions beginning at the first position, and $(2\dd1]$ counts
inversions ending at the last.  Both endpoints may also be prescribed, as in
$[2\dd1]$. Patterns with at least one square bracket are called
\emph{anchored}. Thus an anchored occurrence must use the first letter, the last
letter, or both, as indicated by the brackets.  Anchored patterns will be used
explicitly in Section~\ref{sec:endpoints} and in the search for nonnegative
expressions allowing them.

A pattern with no internal dash is called \emph{contiguous}. The
\emph{contiguous blocks} of a pattern are its maximal segments of letters not
separated by an internal dash. A one-dash pattern has exactly one internal dash,
and a \emph{fully dashed} pattern is a classical permutation pattern that here
has a dash between each pair of successive letters. A $d$-pattern is a pattern
whose underlying permutation has length $d$ and a $d$-\emph{expression} is a
real linear combination of patterns of length at most $d$. It is nonnegative if
all its coefficients are nonnegative, and integral if all its coefficients are
integers. A \emph{pattern function} is a function represented by a real linear
combination of patterns, and a $d$-function is one that has a $d$-expression. An
expression is called open if all its patterns are open.  When we refer to a
nonnegative $d$-function, we mean one having a nonnegative $d$-expression in the
class of patterns under consideration.  Different $d$-expressions may represent
the same function. Although in~\cite{bsgp} the patterns we deal with here were
called ``generalized'', they are now usually referred to as \emph{vincular
  patterns}.

Two expressions define the same function if
they have the same value on every permutation. Thus adding an identically zero
combination of patterns changes an expression but not the function it
represents.  Adding a nonzero function with mean zero on $\clsn$ for all $n$
changes the function while preserving its mean. It may also preserve the
distribution, but a zero mean alone does not ensure this.

As in~\cite[Section 4]{bsgp}, we place in the same symmetry class pattern
functions related by \emph{reversal} or \emph{complementation}, or their
composition, of all their patterns, since the distribution on $\clsn$ of a
pattern function is invariant under these transformations. Reversal reads each
pattern backwards, moving its dashes and endpoint requirements with its letters,
so that $(2\dd31)$ becomes $(13\dd2)$ and $[2\dd1)$ becomes
$(1\dd2]$. Complementation replaces each letter $j$ in a $d$-pattern by $d+1-j$,
leaving the dashes in place, so that $(241\dd3)$ becomes $(314\dd2)$. In both
operations the coefficients stay unchanged. We write $F^r$, $F^c$ and $F^{rc}$
for the results of applying reversal, complementation and their composition,
respectively, to a pattern function $F$. Occurrences correspond under the same
operations on permutations, so
$$
F^r(\tau)=F(\tau^r),\qquad F^c(\tau)=F(\tau^c), \qquad
F^{rc}(\tau)=F(\tau^{rc}).
$$
These identities also show that the operations on pattern functions are
independent of the expressions chosen to represent them.

We also use \emph{complementation of the value}, which replaces $F$ by the
function $\overline F$ defined on an $n$-permutation $\tau$ by
$$
\overline F(\tau)=\binom n2-F(\tau).
$$
This is again a pattern function, since $(1\dd2)+(2\dd1)$ counts all pairs of
positions and thus has value $\binom n2$ on every permutation. It preserves
Mahonicity because the Mahonian distribution is symmetric about $\binom
n2/2$. The three symmetry operations commute and are their own inverses. We will
specify whether we identify functions under reversal and complementation of
patterns alone, as in the original classification, or also under complementation
of the value.

The error in the original proof raises two questions. If a Mahonian function
already has a nonnegative real expression, can its coefficients be made
integers?  And, if its given expression has negative coefficients, can these be
removed, possibly by allowing anchored patterns or longer patterns?

For the first question, Theorem~\ref{thm-main} shows that every Mahonian
function having a nonnegative real open $d$-expression has a nonnegative
integral open $d$-expression. In particular, the fourteen functions in Table~1
of~\cite{bsgp} exhaust the Mahonian functions having a nonnegative real open
$3$-expression, up to reversal and complementation of patterns.  The main new
ingredient adjusts the coefficients of patterns of one fixed length with one
internal dash. If their combination is integer-valued, it has an integer
expression using only patterns already present. Nonnegativity is preserved when
it holds initially.

For the second question, the answer depends on which expressions are allowed.
Section~\ref{sec:counterexample} begins with a function $G$ having no
nonnegative expression of any length using open patterns. Nevertheless, it has a
nonnegative integral $3$-expression once an endpoint may be prescribed. Its
Mahonicity is an earlier result of Foata and Randrianarivony~\cite{fr}, as
explained below. We give an elementary deletion proof because a refinement of it
is needed for our principal example.

That example, $F_{46}$ in Section~\ref{sec:endpoints}, is a Mahonian
$3$-function whose negative coefficients cannot be removed within length three,
even when anchored patterns are allowed. It does have a nonnegative integral
$4$-expression. Thus increasing the lengths of the patterns is sometimes
necessary to achieve nonnegativity for a pattern function. We prove Mahonicity
by fixing the first letter and reflecting the distribution of $G$ on that set of
permutations. A second example, $F_{44}$, is proved Mahonian using a
first-letter refinement deduced from Liu's Theorem~2.2~\cite{liu}.

The computation in Section~\ref{sec:computations}, together with the proofs in
Section~\ref{sec:endpoints}, gives a classification for a larger signed family.
Among functions expressible as $(21)$ plus a real combination of the twelve open
one-dash $3$-patterns, exactly 65 have the Mahonian distribution through length
five, and all 65 are Mahonian. Thus five is a sufficient testing bound for this
family, and examples failing first at length five show that it is sharp. Each of
the 65 functions has a nonnegative integral expression using patterns of length
at most four when anchored patterns are allowed.  Theorem~\ref{family-four}
records these conclusions. The function $F_{46}$ shows that the representation
bound four is also sharp.

Of these 65 functions, 41 are accounted for by the earlier nonnegative
classification and the three symmetry operations. The remaining 24 form ten
classes under those operations. Three classes are identified with earlier
statistics of Foata and Randrianarivony, and the other seven are proved Mahonian
here. None of the 24 has a nonnegative expression using open patterns, even
using longer patterns, but twenty have nonnegative integral $3$-expressions
allowing anchored patterns and the other four require length four. Their
expressions, proof references and symmetry identifications are recorded in
Appendix~\ref{app:signed}.

We also report the search for nonnegative $4$-expressions using open patterns.
It leaves 1,327 classes under the three symmetries that have no real
$3$-expression using open patterns. All pass the tests through length nine, and
one is represented by $\dagstat$ of~\cite[Section 6]{bsgp}, whose Mahonicity is
proved there by a bijection with Haglund's statistic~\cite{haglund}.  The last
observed failures in the two searches occur at lengths five and seven,
respectively. We end by separating the finite-test question suggested by these
observations from the broader question of whether anchored patterns and longer
patterns always allow negative coefficients to be removed.  We also pose several
further questions arising from the results presented here.

\section{Nonnegative coefficients and integrality}\label{sec:integrality}

Throughout this section, all patterns are open.

The incorrect step in the original proof tried to recover individual
coefficients by evaluating a function on permutations of the same length as its
patterns. However, patterns with the same ordering of their letters, but
different positions of their dashes, cannot be distinguished in this way.  Our
aim is therefore to show that a Mahonian function with a nonnegative real
$d$-expression also has a nonnegative integer $d$-expression.

The pattern $(1)$ counts letters in a permutation, so its value on every
$n$-permutation is $n$. Its coefficient in a Mahonian pattern function must
therefore be zero, since a Mahonian function has value zero on the single
1-permutation and every longer pattern vanishes there. We will thus ignore
the pattern $(1)$ throughout this section.

A central identity in this paper is the rewriting called \emph{upgrading}
in~\cite[Section 3, identity (2)]{bsgp}. An example is
\begin{equation}\label{upgrading}
(2\dd1)=(21)+(23\dd1)+(32\dd1)+(31\dd2).
\end{equation}
An occurrence of $(2\dd1)$, which is an inversion, in a permutation $\tau$ is
counted by $(21)$ if its two letters are adjacent. Otherwise, consider the
letter immediately following the first of the two letters of the
inversion. According as that letter is greater than both letters of the
inversion, between them in size, or smaller than both, we respectively obtain an
occurrence of $(23\dd1)$, $(32\dd1)$ or $(31\dd2)$. Each original occurrence is
counted exactly once.  Selecting instead the letter immediately preceding the
second letter of the inversion gives
\begin{equation}\label{upgrading-after-dash}
(2\dd1)=(21)+(2\dd31)+(3\dd21)+(3\dd12).
\end{equation}
Equating the two expressions gives
\begin{equation}\label{upgrading-id-3-patts}
(23\dd1)+(32\dd1)+(31\dd2)
=(2\dd31)+(3\dd21)+(3\dd12).
\end{equation}

Upgrading, instead, $(1\dd2)$ by inserting a new letter in two different ways
(equivalently, by reversing all the patterns in~\eqref{upgrading-id-3-patts}) we
obtain
\begin{equation}\label{upgrading-noninv}
(1\dd23)+(1\dd32)+(2\dd13)
=(12\dd3)+(13\dd2)+(21\dd3).
\end{equation}

Thus adding, to a pattern function $F$, a number $w$ to the coefficient of each
pattern on one side in~\eqref{upgrading-id-3-patts} or~\eqref{upgrading-noninv}
and subtracting $w$ from each coefficient on the other leaves $F$
unchanged. Analogous identities arise by extending any $(d-1)$-pattern with one
internal dash.  Consider an occurrence of a $(d-1)$-pattern in which the two
contiguous blocks are separated by at least one letter of the
permutation. Extend it to an occurrence of a $d$-pattern by selecting either the
first or the last of these intervening letters. For each of these two ways of
extending an occurrence, there are $d$ possible resulting patterns, one for each
possible relative size of the selected letter. The sum of the patterns obtained
by selecting the first letter equals the sum obtained by selecting the last,
because both count every original occurrence with at least one intervening
letter exactly once.

Our aim is to show that a Mahonian $d$-function with nonnegative real
coefficients can be expressed with nonnegative integer coefficients, without
using longer patterns. This is Theorem~\ref{thm-main}, to be stated and proved
later, after a couple of lemmas. The weight arguments and upgrading
in~\cite{bsgp} first reduce the given nonnegative expression for such a Mahonian
$d$-function to contiguous patterns of length less than~$d$ and patterns of
length $d$ with one internal dash. Evaluating on short permutations then
recovers the contiguous coefficients individually and shows that they are
integers. The remaining one-dash part is consequently integer-valued, but its
individual coefficients need not be integers.  We will adjust them using
identities such as \eqref{upgrading-id-3-patts}. A digraph records how these
identities fit together and allows us to make the adjustments while preserving
nonnegativity.

\begin{figure}[htbp]
  \centering
  \begin{tikzpicture}[
    x=1mm,y=1mm,
    >=stealth,
    vertex/.style={circle,draw,inner sep=2pt},
    every edge/.style={draw,->}
  ]
    \node[vertex] (s) at (0,0) {$\source$};
    \node[vertex] (u) at (50,25) {\small$(12,1)$};
    \node[vertex] (v) at (50,-25) {\small$(21,1)$};
    \node[vertex] (t) at (100,0) {$\sink$};

    \tikzset{
      pattern/.style={
        midway,sloped,fill=white,inner sep=1pt,
        font=\small
      }
    }

    \path
      (s) edge[bend left=24]
        node[pattern] {$(1\dd23)$} (u)
      (s) edge
        node[pattern] {$(1\dd32)$} (u)
      (s) edge[bend right=24]
        node[pattern] {$(2\dd13)$} (u)

      (u) edge[bend left=24]
        node[pattern] {$(12\dd3)$} (t)
      (u) edge
        node[pattern] {$(13\dd2)$} (t)
      (u) edge[bend right=24]
        node[pattern] {$(21\dd3)$} (t)

      (s) edge[bend left=24]
        node[pattern] {$(2\dd31)$} (v)
      (s) edge
        node[pattern] {$(3\dd12)$} (v)
      (s) edge[bend right=24]
        node[pattern] {$(3\dd21)$} (v)

      (v) edge[bend left=24]
        node[pattern] {$(23\dd1)$} (t)
      (v) edge
        node[pattern] {$(31\dd2)$} (t)
      (v) edge[bend right=24]
        node[pattern] {$(32\dd1)$} (t);
  \end{tikzpicture}
  \caption{The digraph for $d=3$. The two internal vertices are $(12,1)$ and
    $(21,1)$.  Their respective identities are~\eqref{upgrading-noninv}
    and~\eqref{upgrading-id-3-patts}.  At each internal vertex, the sum of the
    patterns on the entering edges equals the sum of those on the leaving
    edges. Every path from $\source$ to $\sink$ chooses one entering and one
    leaving edge at the same internal vertex.}
  \label{fig:digraph-d3}
\end{figure}
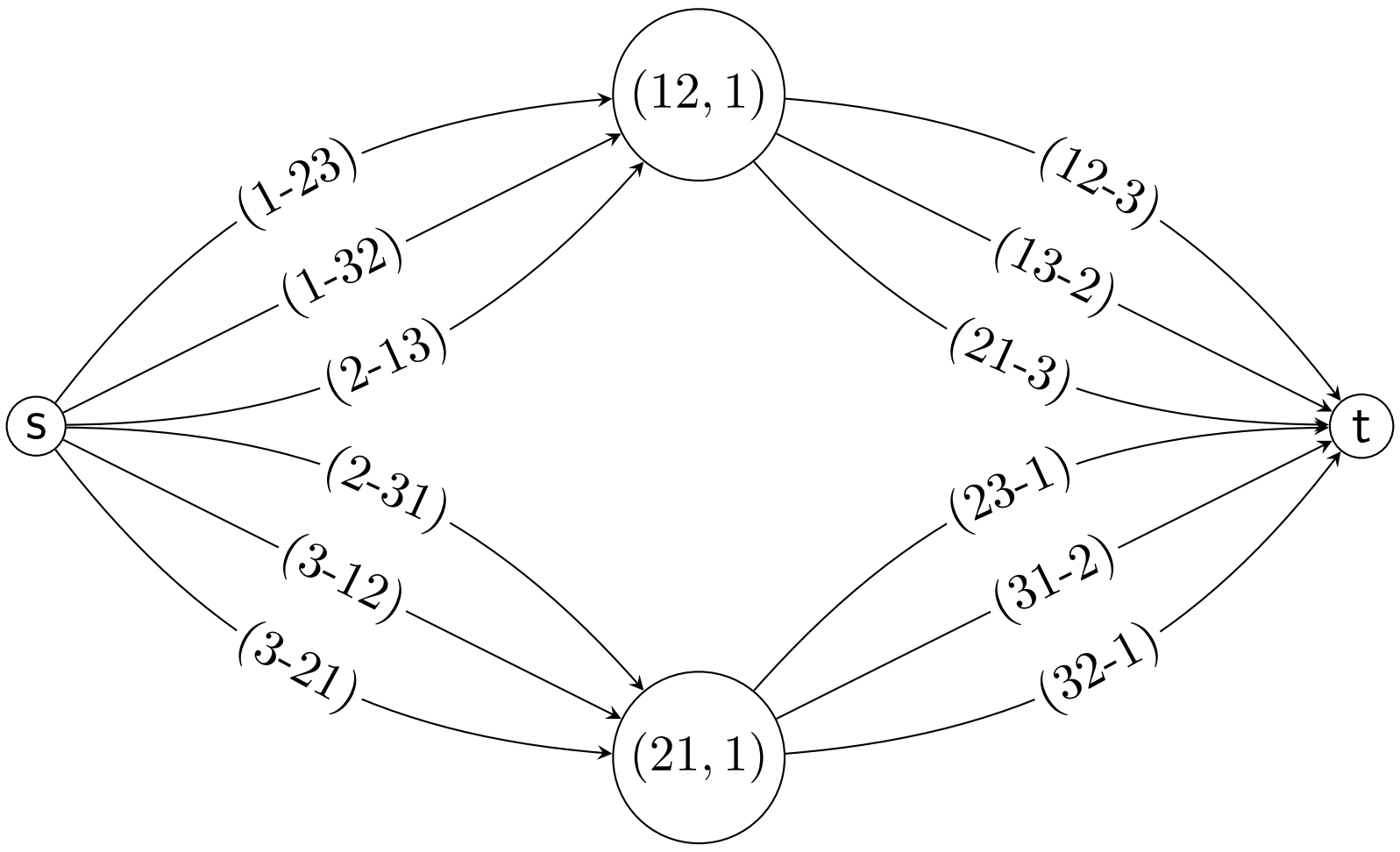

\begin{figure}[htbp]
  \centering
  \begin{tikzpicture}[
    x=1mm,y=1mm,
    >=stealth,
    vertex/.style={circle,draw,inner sep=2pt},
    every edge/.style={draw,->},
    pattern/.style={
      midway,sloped,fill=white,inner sep=1pt,font=\small
    }
  ]
    \node[vertex] (s) at (0,0) {$\source$};
    \node[vertex] (u) at (43,0) {\small$(213,1)$};

    \node[vertex] (v123) at (94,24) {\small$(123,2)$};
    \node[vertex] (v132) at (94,0) {\small$(132,2)$};
    \node[vertex] (v213) at (94,-24) {\small$(213,2)$};

    \node[vertex] (t) at (140,0) {$\sink$};

    \path
      (s) edge[bend left=45]
        node[pattern] {$(3\dd124)$} (u)
      (s) edge[bend left=15]
        node[pattern] {$(3\dd214)$} (u)
      (s) edge[bend right=15]
        node[pattern] {$(2\dd314)$} (u)
      (s) edge[bend right=45]
        node[pattern] {$(2\dd413)$} (u);

    \path
      (u) edge
        node[pattern] {$(23\dd14)$} (v123)
      (u) edge
        node[pattern] {$(24\dd13)$} (v132)
      (u) edge[bend left=14]
        node[pattern] {$(31\dd24)$} (v213)
      (u) edge[bend right=14]
        node[pattern] {$(32\dd14)$} (v213);

    \path
      (v132) edge
        node[pattern] {$(241\dd3)$} (t);

    \node[anchor=west] at (0,-40) {\sf Level $0$};
    \node at (43,-40) {\sf Level $1$};
    \node at (94,-40) {\sf Level $2$};
    \node[anchor=east] at (140,-40) {\sf Level $3$};
  \end{tikzpicture}
  \caption{All four edges entering and all four edges leaving the vertex
    $(213,1)$ in the digraph $\cld_4$.  Each vertex is labelled by its
    permutation and level. In particular, $(213,1)$ and $(213,2)$ are distinct
    vertices.  The path with edge patterns $(2\dd413)$, $(24\dd13)$ and
    $(241\dd3)$ is shown in full. Other edges and vertices are omitted.}
  \label{fig:path-d4}
\end{figure}
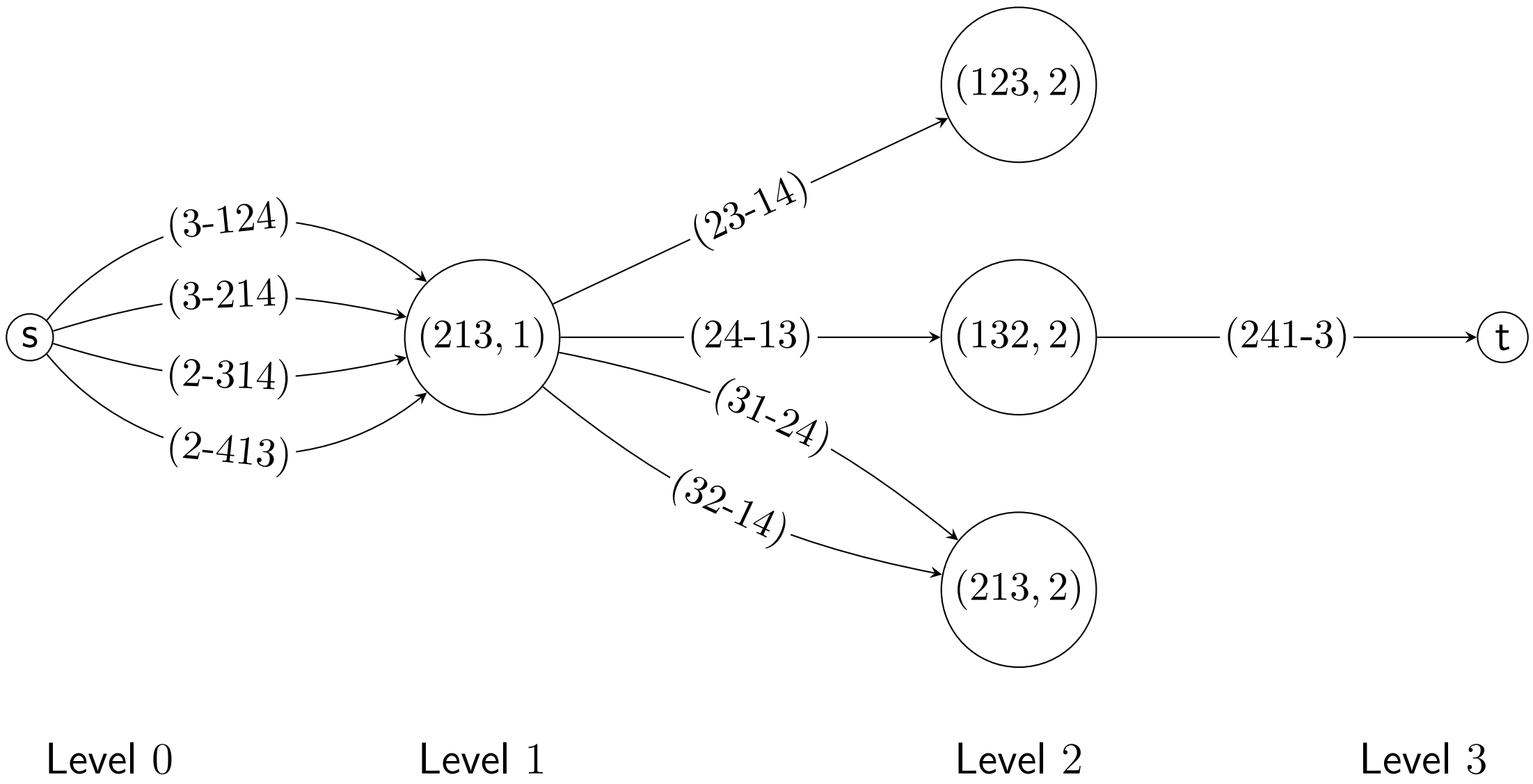

\medskip
\noindent\textbf{The digraph $\cldd$ and the identities it records.} (See
Figures~\ref{fig:digraph-d3} and~\ref{fig:path-d4}.)  Let $d\geq3$. The internal
vertices of $\cldd$ are the pairs $(\tau,i)$, for $1\leq i\leq d-2$, where
$\tau$ is a $(d-1)$-permutation and $i$ is its \emph{level}.  Thus each internal
level contains one vertex for each $(d-1)$-permutation. We also have the initial
vertex $\source$ at level $0$ and the final vertex $\sink$ at level $d-1$.  The
edges are the $d$-patterns with exactly one internal dash. An edge
$$
\pi=(\pi_1\cdots\pi_i\dd\pi_{i+1}\cdots\pi_d)
$$
goes from level $i-1$ to level $i$. Its initial vertex is obtained by deleting
$\pi_i$, the letter just before the dash, and standardizing the remaining
letters, that is, replacing the smallest by $1$, the next smallest by $2$, and
so on. The resulting permutation, together with the level $i-1$, specifies the
vertex. Similarly, delete $\pi_{i+1}$, the letter just after the dash, and
standardize to obtain the final vertex of the edge, at level $i$.  When $i=1$
the initial vertex is $\source$, and when $i=d-1$ the final vertex is
$\sink$. Different patterns may give edges with the same initial and final
vertices.

At an internal vertex $(\tau,i)$, insert a dash after the $i$-th letter of
$\tau$. The two extensions described above give precisely the patterns on the
edges incident with this vertex. Selecting the last intervening letter gives the
entering edges, while selecting the first gives the leaving edges.  The same
counting argument that gave identity~\eqref{upgrading-id-3-patts} therefore
shows that the sum of the patterns on the entering edges equals the sum of those
on the leaving edges.

Every internal vertex has $d$ entering and $d$ leaving edges, one for each
possible relative size of the inserted letter. Following entering edges
backwards leads to $\source$, and following leaving edges leads to $\sink$.
Thus every internal vertex belongs to a path from $\source$ to $\sink$.

For a real combination $G$ of the edge patterns, give each edge $e$ weight $c_e$
equal to its coefficient, including zero coefficients.  The identities at the
internal vertices allow us to adjust these weights without changing $G$. The
following lemma records the adjustments we will use.

\begin{lemma}\label{weight-adjustments}
Assign a real number $h_v$ to every internal vertex of $\cldd$,
and let $h_{\source}=h_{\sink}=0$. For each edge $e$ from $u$ to $v$,
replace its weight $c_e$ by
\begin{equation}\label{change-weights}
c_e+h_u-h_v.
\end{equation}
Then the new weights represent the same pattern function $G$.
The sum of the weights along every path from $\source$ to $\sink$
is also unchanged.
\end{lemma}

\begin{proof}
For each internal vertex $v$, the change adds $h_v$ to the weight
of every leaving edge and subtracts $h_v$ from the weight of every
entering edge. Thus we have added $h_v$ times the sum of the
patterns on its leaving edges and subtracted $h_v$ times the sum
of the patterns on its entering edges. The two sums are equal as
functions by the identity at $v$, so these contributions cancel.
Doing this at every internal vertex therefore leaves $G$ unchanged.

A path through an internal vertex uses one entering edge and one leaving
edge. Their changes involving $h_v$ are $-h_v$ and $h_v$, which cancel. Since
$h_{\source}=h_{\sink}=0$, the total change along any path from $\source$ to
$\sink$ is zero.
\end{proof}

The idea of the argument is to push fractional coefficients forward through this
digraph, leaving only integer values in its wake.  If $G$ is integer-valued,
Lemma~\ref{path-values} will express every path sum as a sum and difference of
integer values of $G$, showing that the path sum is an integer.

At the first internal level, this forces all weights entering a given vertex to
have the same fractional part.  Namely, choose two edges from $\source$ to the
same vertex $v$. Complete each to a path from $\source$ to $\sink$ by using the
same continuation from $v$ to $\sink$. Both complete paths have integer weight
sums. The difference of these two sums cancels the common continuation, leaving
the difference between the two entering weights. That difference is therefore an
integer, so the two weights must have the same fractional part.  Subtracting
their common fractional part from the entering weights and adding it to the
leaving weights makes the entering weights integers without changing $G$.

We then proceed level by level. Once the earlier weights are integers, the same
comparison works at the next level.  The final edges must also be integers,
since each completes a path whose total and preceding weights are
integers. Nonnegativity survives because we round entering weights down and
increase leaving weights.

We first justify the connection between function values and path sums.  Given a
path, we will construct a permutation whose occurrences using both endpoints
correspond exactly to its edges. Subtracting the values on the words with one
endpoint deleted, and adding back the value with both deleted, will isolate
these occurrences. The construction uses $d-1$ letters in an initial block and
$d-1$ in a final block, giving the bound $2d-2$ in the lemma.

When we evaluate a pattern function on a word $w$ of $n$ distinct real numbers,
we mean its value on the \emph{standardization} of $w$, which is the permutation
of $[n]$ obtained by replacing its smallest letter by 1, its next smallest by 2,
and so on. For example, the standardization of 4629 is 2314.

\begin{lemma}\label{path-values}
  Let $d\geq3$, let $G$ be a real combination of $d$-patterns with one internal
  dash, and assign the coefficients of the patterns in $G$ to the digraph
  $\cldd$. For every path from $\source$ to $\sink$, there is a $(2d-2)$-permutation
  $\tau$ for which the sum of the weights along the path is
  \begin{equation}\label{end-difference}
G(\tau)-G(\tau^-)-G(\tau^+)+G(\tau^0),
\end{equation}
where $\tau^-$, $\tau^+$ and $\tau^0$ are obtained from $\tau$ by
deleting its first letter, its last letter, and both its first and
last letters, respectively.
\end{lemma}

\begin{proof}
A path has one edge for each dash position $i=1,\ldots,d-1$.
We first construct a word of distinct real numbers
$$
w=x_1\cdots x_{d-1}y_1\cdots y_{d-1}
$$
such that, for each $i$, the subword $x_1\cdots x_i y_i\cdots y_{d-1}$ has the
relative order required by the corresponding edge pattern, with the dash
separating the $x$'s from the $y$'s. Standardizing $w$ will then give the
required permutation $\tau$.

First choose distinct real numbers $x_1,y_1,\ldots,y_{d-1}$ in the relative
order required by the first edge.%
\footnote{Instead of real (or rational) numbers we could keep a permutation of
  integers at each stage, by introducing a new letter with value $r$, and
  incrementing every existing letter whose value is at least $r$. Using real
  numbers makes room for the new letter without changing any previous relative
  order.}
In passing from edge $i$ to edge $i+1$, the letter $y_i$ disappears from the
selected subword and $x_{i+1}$ is introduced. The common vertex says precisely
that the two required orders agree on the $d-1$ shared letters
$$
x_1,\ldots,x_i,y_{i+1},\ldots,y_{d-1}.
$$
Their values have already been chosen, and the next edge specifies where
$x_{i+1}$ must lie relative to them. We can choose it in the corresponding open
interval, possibly unbounded, avoiding all numbers already used. Repeating this
step constructs $w$. Let $\tau$ be its standardization. This changes the values
of the letters but preserves their positions and relative order. We continue to
use $x_j$ and $y_j$ to identify the letters in these positions after
standardization.

Deleting an endpoint preserves every occurrence that avoids it and creates no
new occurrences, because it does not change which surviving letters are
adjacent. Standardizing afterwards also preserves their relative order. In
\eqref{end-difference}, an occurrence using the first endpoint but not the last
contributes once with a plus sign and once with a minus sign, and likewise for
the last endpoint. An occurrence using neither contributes with signs
$+,-,-,+$. Thus all these occurrences cancel, leaving exactly those that use
both endpoints.

For a fixed dash position $i$, an occurrence using both endpoints must use the
first $i$ and last $d-i$ letters of $\tau$. These are precisely the letters
$$
x_1\cdots x_i y_i\cdots y_{d-1}
$$
used in the construction. Thus there is exactly one surviving occurrence for
each dash position, and its pattern is the corresponding edge of the chosen
path. Summing their coefficients gives the required path sum.
\end{proof}

For a concrete example of this construction and cancellation, let $d=4$ and take
the path
$$
(2\dd413),\qquad(24\dd13),\qquad(241\dd3).
$$
Start with $x_1=2$, $y_1=4$, $y_2=1$ and $y_3=3$. The next edge requires
$y_2<x_1<y_3<x_2$, so choose $x_2=5$. The last edge requires $x_3<x_1<y_3<x_2$,
so choose $x_3=0$. We obtain
$$
w=250413,\qquad \tau=361524.
$$
The three selected subwords, with their dashes indicated, are $3\dd524$,
$36\dd24$ and $361\dd4$. They standardize to the three edge patterns above and
all use both endpoints. In general, the edge patterns need not have the same
underlying permutation.  They only need to agree on their shared letters.

Here the alternating difference is
$$
G(361524)-G(61524)-G(36152)+G(6152).
$$
The following table tracks four sample occurrences, one for each possibility
concerning the endpoints. These are examples, not a list of all patterns
contributing to $G(\tau)$. Let $a,b,c,e$ be the coefficients of $(4\dd312)$,
$(24\dd13)$, $(2\dd413)$ and $(4\dd132)$, respectively. They need not be equal.
\begin{center}
\small
\begin{tabular}{llll}
\toprule
Occurrence & Endpoints used & Words containing it & Contribution\\
\midrule
$3\dd524$ & Both & $\tau$ & $c$\\
$6\dd524$ & Last only & $\tau,\tau^-$ & $a-a=0$\\
$36\dd15$ & First only & $\tau,\tau^+$ & $b-b=0$\\
$6\dd152$ & Neither & $\tau,\tau^-,\tau^+,\tau^0$ & $e-e-e+e=0$\\
\bottomrule
\end{tabular}
\end{center}
For instance, $6\dd524$ has pattern $(4\dd312)$. It is counted with
coefficient $a$ in both $G(\tau)$ and $G(\tau^-)$, and the signs of
these two terms are opposite. It is absent from the other two words
because they omit the last letter. Similarly, $36\dd15$ has pattern
$(24\dd13)$ and contributes $b-b=0$ through $\tau$ and $\tau^+$.
Standardization changes the letters' values but not their pattern,
which is why the coefficient stays the same within each cancellation.

The cancellation concerns individual occurrences. In particular, $36\dd15$
cancels, but $36\dd24$, another occurrence of the same pattern $(24\dd13)$, uses
both endpoints and survives. Every occurrence missing an endpoint cancels in the
same way as one of the sample rows. The only survivors are $3\dd524$, $36\dd24$
and $361\dd4$, so the difference is the sum of the coefficients of $(2\dd413)$,
$(24\dd13)$ and $(241\dd3)$, each counted once.

We can now carry out the successive adjustment of coefficients described
above. No assumption about the signs of the coefficients is needed to obtain an
integer expression.

\begin{lemma}\label{onegap}
  Let $G$ be a real linear combination of patterns of length $d\ge2$ with
  exactly one internal dash. If $G$ is integer-valued on all permutations, then
  it has an integer expression using only patterns with nonzero coefficients in
  $G$.  If the given coefficients are nonnegative, the integer expression can
  also be chosen nonnegative. Some coefficients may become zero, so
  patterns present in the original expression may disappear.
\end{lemma}

\begin{proof}
  For $d=2$, the two coefficients are $G(12)$ and $G(21)$, so they are
  already integers. Suppose $d\geq3$, and assign the coefficients of $G$ to the edges
  of $\cldd$. Every internal vertex belongs to a path from $\source$ to $\sink$. By Lemma~\ref{path-values}, the sum of the weights along any such path
  can be expressed as $G(\tau)-G(\tau^-)-G(\tau^+)+G(\tau^0)$. Since $G$ is
  integer-valued on the permutations involved, every path from $\source$ to $\sink$
  therefore has an integer sum of weights.
  
  We process the internal vertices in increasing order of their levels. We prove
  by induction that, when we reach a vertex $v$, all edges at levels strictly
  before those entering $v$ have integer weights. At the first level there are
  no such edges, so the assertion holds trivially at that stage. The operation
  at $v$ will make its entering weights integers while changing only its
  entering and leaving weights. Once all vertices at that level have been
  processed, the assertion therefore holds for the next level.

  Take two entering edges with current weights $a$ and $b$, and choose paths
  from $\source$ to their initial vertices. The weights along these initial
  paths have integer sums, say $M_1$ and $M_2$. Follow both entering edges by
  one fixed path from their common endpoint~$v$ to $\sink$, whose weight sum we
  call $S$.  The two complete path sums are
$$
M_1+a+S\qquad\hbox{and}\qquad M_2+b+S.
$$
Both sums are integers, so their difference $M_1+a-M_2-b$ is an integer.  As
$M_1-M_2$ is an integer, $a-b$ must be an integer, so $a$ and $b$ must have the
same fractional part. Since this applies to all pairs of edges entering $v$,
their weights must all have the same fractional part.

Call this fractional part $f_v$, with $0\leq f_v<1$. Subtract $f_v$ from every
entering weight and add it to every leaving weight.  The entering weights become
integers. Applying Lemma~\ref{weight-adjustments} with $h_v=f_v$ and all other
vertex numbers zero shows that both $G$ and every complete path sum remain
unchanged.  We may therefore repeat the argument at every vertex of the next
level.

After all internal vertices have been processed, the only edges whose
integrality remains to be checked are those into $\sink$.  Since all preceding
weights are integers, and the sum of weights for an entire path from $\source$
to $\sink$ is also an integer, the edges into $\sink$ must now have integer
weights. This proves integrality of the final expression.

If the original weights are nonnegative, they remain so throughout.  Subtracting
the fractional part from a nonnegative entering weight rounds it down to a
nonnegative integer, and adding that fractional part to a leaving weight only
increases it.

Finally, no previously absent pattern is introduced in the final expression. Let
$f_{\source}=f_{\sink}=0$. An edge $e$ from $u$ to $v$ has been increased by
$f_u$ and decreased by $f_v$, so if its initial weight was $c_e$ then its final
weight, which is an integer, is $c'_e=c_e+f_u-f_v$. If $c_e=0$, then $c'_e$ is
an integer strictly between $-1$ and $1$, and hence is zero. This proves the
assertion that only patterns present in the original expression belong to the
final expression.
\end{proof}
\begin{remark}
  Note that the proof of Lemma~\ref{onegap} only needs $G$ to be integer-valued
  for permutations of length up to $2d-2$.
\end{remark}

We now return to the Mahonian functions with which we began. The preparation
from~\cite{bsgp} separates the shorter contiguous terms from the one-dash
terms. Evaluation determines the former coefficients, and Lemma~\ref{onegap}
handles the latter. We can therefore state and prove the promised result.

\begin{theorem}\label{thm-main}
  Let $M$ be a Mahonian $d$-function with a nonnegative real $d$-expression
  using open patterns. Then $M$ can be expressed as
  a nonnegative integer linear combination of such patterns of length at most
  $d$.
\end{theorem}

\begin{proof}
We may assume $d\geq2$. The weight argument in the proof of
Theorem~6 of~\cite{bsgp} excludes open patterns with more than one internal
dash, because their means grow faster than the Mahonian mean $\binom n2/2$.
Upgrading the shorter one-dash patterns and comparing weights as in the proof
of Corollary~7 there then gives $M=H+G$, where $H$ uses contiguous patterns
of lengths less than $d$ and $G$ uses length-$d$ patterns with one internal
dash. Both expressions have nonnegative real coefficients. These arguments
use only nonnegativity and the Mahonian mean, and apply to real coefficients
by taking sums of coefficients in place of numbers of patterns.

We show by induction on pattern length that the coefficients of $H$ are
integers.  The coefficient of the pattern $(1)$ is zero. For $2\leq k<d$,
evaluate $M$ on a $k$-permutation~$\tau$. Longer patterns vanish, and among the
contiguous $k$-patterns only the one with underlying permutation $\tau$
contributes, once. Its coefficient is therefore the integer $M(\tau)$ minus the
contribution of the shorter contiguous patterns, whose coefficients are integers
by induction. When $d=2$, $H=0$.

Consequently $G=M-H$ is integer-valued. Lemma~\ref{onegap} gives a nonnegative
integer expression for $G$. Adding back $H$ proves the theorem.
\end{proof}

\begin{remark}
The integrality conclusion extends beyond Mahonian functions.
A modification of the argument shows that any integer-valued
function with a nonnegative real expression using patterns of
length at most $d$, all open, has a
nonnegative integer expression using patterns of length at most
$d$, provided its mean on $\clsn$ is $O(n^2)$. We omit the proof.
\end{remark}

\begin{question}
  For a nonnegative expression, the quadratic growth condition excludes
  patterns with more than one internal dash. More generally, for such an
  expression, a mean of $O(n^j)$ excludes patterns with more than
  $j-1$ internal dashes, but our argument for making the coefficients integers
  deals only with the one-dash patterns. Is there an analogous integrality
  result that holds for means of higher degree, or additional assumptions that
  would make such a result possible? 
\end{question}

\begin{remark}
In Appendix~\ref{app:baj} we show how a certain pattern function with a cubic mean can be written as a 4-expression.
\end{remark}

For later use, we also record the coefficient sums supplied by the weight
argument in~\cite[proof of Corollary 7]{bsgp}. In the form $M=H+G$ above, the
sum for the contiguous patterns of length $k$ is $k!/2$ for $2\leq k<d$, and the
sum for the length-$d$ patterns with one internal dash is $d!/2$. The
coefficient changes in Lemma~\ref{onegap} preserve the latter sum, because each
internal vertex has $d$ entering and $d$ leaving edges. Once the coefficients
are integers, these sums count patterns with multiplicity. In particular, for
$d=3$ the expression consists of one of $(12)$ and $(21)$ together with three
3-patterns having one internal dash.

As in~\cite{bsgp}, the following corollary applies to equivalence classes of
pattern functions under reversal and complementation, as defined in the
introduction.

\begin{corollary}
  Every Mahonian 3-function with a nonnegative real $3$-expression using
open patterns is equal, up to reversal and complementation of
its patterns, to one of
the fourteen functions in Table~1 of~\cite{bsgp}.
\end{corollary}
\begin{proof}
Theorem~\ref{thm-main} supplies a nonnegative integer expression, to which
the classification in~\cite{bsgp} applies. The three functions left
conjectural in that table were subsequently proved Mahonian by Foata
and Zeilberger~\cite{fz}.
\end{proof}

Complementation (subtraction from $\binom n2$) of the value of a $d$-function is
not needed in this corollary. The table already exhausts the nonnegative
expressions under reversal and complementation of patterns. Complementation of
the value will matter when we consider expressions with negative coefficients in
the next section.

\begin{remark}
  The proof of Theorem~\ref{thm-main} uses only integer values and the mean
  $\binom n2/2$, rather than the full Mahonian distribution. In fact, integer
  values through length $2d-2$, together with this mean at every length, suffice
  for its conclusion. This does not imply that a function satisfying these
  weaker conditions is Mahonian.
\end{remark}

There is one further consequence of the path argument that will be useful in
comparing the functions found by computation. If two expressions agree on
sufficiently short permutations, we can certify that they are the same function
at every length.

\begin{corollary}\label{equality}
Two real combinations of patterns of length $d$ with one internal dash
are equal as functions if they agree on all permutations of length at
most $2d-2$.
\end{corollary}
\begin{proof}
For $d=2$, evaluation on $12$ and $21$ determines both coefficients.
For $d\geq3$, apply Lemma~\ref{path-values} to the difference of the
two functions.
Every complete path is realized on a $(2d-2)$-permutation. The four
terms in~\eqref{end-difference} of Lemma~\ref{path-values} use lengths $2d-2$, $2d-3$, $2d-3$
and $2d-4$, respectively, so they all vanish by hypothesis. Every
complete path therefore has weight sum zero.

The sum along a path from $\source$ to a vertex $v$ is now independent of the
chosen path, because following either choice by one fixed path from $v$ to
$\sink$ gives total zero. Call this sum $h_v$. Then $h_{\source}=h_{\sink}=0$,
and for an edge from $u$ to $v$ we have $h_v=h_u+c_e$. Consequently the
change~\eqref{change-weights} makes every edge weight zero without changing the
function. The original difference is therefore identically zero, as required.
\end{proof}

\begin{remark}
For expressions consisting of contiguous patterns of lengths less than $d$ and
patterns of length $d$ with one internal dash, this also gives a finite test for
equality.  Values on permutations of lengths less than $d$ determine the shorter
contiguous coefficients individually. Once these agree, the corollary determines
equality of the remaining one-dash parts from values through length $2d-2$.
\end{remark}

This observation is related to the Mahonicity question in
Section~\ref{sec:computations}, but does not answer it. Here we require equality
on each individual permutation. A distribution records the values and their
multiplicities without specifying which permutation receives each value. Thus
the corollary does not show that agreement with the Mahonian distributions
through a given length forces agreement at later lengths. The reduction to the
expressions in the preceding remark requires a separate argument about means. In
Section~\ref{sec:finite-tests} we show that the tests through length $2d-1$
already force the Mahonian mean at every length, which justifies that reduction
for nonnegative expressions.

\section{What changes when anchored patterns are
  allowed}\label{sec:counterexample}

Theorem~\ref{thm-main} shows that a nonnegative expression of open patterns can
be turned into one with nonnegative integer coefficients without increasing the
maximum pattern length. We now turn to removing negative coefficients. Our first
example is a function for which this is impossible if the patterns must be open,
even if arbitrarily long patterns are allowed. However, this same function can
be turned into an equivalent nonnegative integral $3$-expression if anchored
patterns are allowed. This will clear the way for the stronger obstruction in
the next section.

The example also has no nonnegative expression using open patterns after any
combination of the three symmetries. Complementing its value turns out to give
the same function as complementing all its patterns. Its symmetry class
therefore consists of $G$, $G^r$, $G^c$ and $G^{rc}$.

Our example is the function
\begin{equation}\label{G-patterns}
G=(21)-(2\dd13)+(21\dd3)+(2\dd31)+(31\dd2)+(32\dd1).
\end{equation}
We first rewrite $G$ in terms of the \emph{comajor index}, the number of
descents, and the last letter of the permutation. This gives a simple
description by deleting the last letter, and reversing that deletion proves
Mahonicity by insertion. This is the reverse complement of the earlier
statistic $S_4$ in~\cite[Conjecture 11]{bsgp}, proved Euler--Mahonian
in~\cite[Section 9]{fr}. Vajnovszki~\cite[Theorem 2]{vaj} gives a related
deletion proof. The direct proof here also leads to the first-letter
refinement we shall need. We will then show that appending a letter can decrease
$G$, which is impossible for a nonnegative combination of open patterns. A separate
comparison on short permutations will exclude every real $2$-expression. Finally, a relation between
complementing all patterns and complementing the value will exclude the entire
symmetry class.

Write $\comaj$ for the comajor index, in which a descent in position $i$ of an
$n$-permutation contributes $n-i$, the number of letters in positions
$i+1,\ldots,n$, after the first letter of the descent. The second letter of the
descent is counted by $(21)$. Each later letter, together with the descent,
forms one of $(21\dd3)$, $(31\dd2)$ and $(32\dd1)$, according to its relative
size. Hence
$$
\comaj=(21)+(21\dd3)+(31\dd2)+(32\dd1).
$$
Consequently $G=\comaj+(2\dd31)-(2\dd13)$. To interpret the difference of the
last two patterns, fix an earlier letter $x$ and consider the later adjacent
pairs with one letter smaller and one larger than $x$.  The two patterns
distinguish the two possible directions of change.  Their difference is
determined by the first and last letters of the suffix following $x$, which
leads to the following description of $G$.

\begin{lemma}\label{G-mahonian}
  For an $n$-permutation $\tau$ with last letter $\ell$, the function $G$
  in~\eqref{G-patterns} satisfies
  \begin{equation}\label{G-comaj}
G(\tau)=\comaj(\tau)-\des(\tau)+n-\ell.
\end{equation}
The function $G$ is Mahonian.
\end{lemma}

\begin{proof}
We show first that
\begin{equation}\label{crossings}
(2\dd31)(\tau)-(2\dd13)(\tau)=n-\ell-\des(\tau).
\end{equation}
Fix a letter $x$ other than the last letter and read the suffix
following it. Each descent from a letter larger than $x$
to one smaller than $x$ gives an occurrence of $(2\dd31)$ beginning
with $x$. Each ascent from a letter smaller than $x$ to one
larger than~$x$ gives an occurrence of $(2\dd13)$ beginning with $x$.
For example, the letters $3,1,4$ have relative order $2,1,3$, so an
earlier $3$ followed by the adjacent pair $1,4$ gives the latter pattern.

As we read the suffix, changes from larger than $x$ to smaller than $x$
alternate with changes in the opposite direction. After a change to a smaller
letter, we must return to a larger letter before another change from larger to
smaller can occur. The two kinds of change therefore cancel in pairs, except
possibly for one. There is one extra downward change if the suffix begins above
$x$ and ends below $x$, one extra upward change if it begins below $x$ and ends
above $x$, and equal counts if its endpoints are on the same side of $x$. (Here,
``above $x$'' means being greater than $x$, ``below'' smaller than $x$.)

In all cases, the number of downward changes minus the number of upward changes
equals one if the last letter is below $x$, minus one if the first letter of the
suffix is below $x$, with zero contributed by either condition when it does not
hold. Summing over $x$, the first count is the number of letters larger than
$\ell$, namely $n-\ell$.  The second counts letters whose immediate successor is
smaller, namely the descents of~$\tau$. This proves~\eqref{crossings}, and
adding $\comaj(\tau)$ gives~\eqref{G-comaj}.

Deleting the last letter reduces the comajor index by $\des(\tau)$, as each
earlier descent has its weight reduced by one, and a descent at the last
position, whose weight is one, disappears.  Standardizing the remaining word
preserves its descents. Thus, if~$\sigma$ is the resulting $(n-1)$-permutation,
the formula becomes
$$
G(\tau)=\comaj(\sigma)+n-\ell.
$$
We now reverse the deletion, using the same type of insertion argument as
in~\cite[Proposition 9]{bsgp}. For $n\geq2$, start with $\sigma\in\cls_{n-1}$
and append a letter of value $k$, increasing each old letter at least $k$ by
one. For the resulting $n$-permutation $\tau$, the deletion description gives
$$
G(\tau)=\comaj(\sigma)+n-k.
$$
As $k$ runs from 1 to $n$, the increments run through $0,1,\ldots,n-1$.  Every
$n$-permutation is obtained uniquely in this way. Comajor index is Mahonian,
since it is major index after reversing and complementing the
permutation. Appending a letter of value $k$ likewise increases the inversion
number by $n-k$. Since $\comaj$ and $\inv$ have the same distribution on
$\cls_{n-1}$, adding each of $0,1,\ldots,n-1$ to all their values gives the same
distribution on $\cls_n$. Thus $G$ is Mahonian.  Together with $G(1)=0$, this
proves the lemma.
\end{proof}

It remains to show that the negative coefficient in~\eqref{G-patterns} cannot be
removed by finding another expression. The obstruction is simple.  Deleting an
endpoint preserves every occurrence that avoids it, as in
Lemma~\ref{path-values}. Thus a nonnegative combination of open patterns cannot
increase when an endpoint is deleted and the remaining word is standardized.
The values of $G$ will violate this necessary condition.

Recall that for a function $F$ on $\clsn$ and $\tau\in\clsn$, $\overline F$ is
defined by $\overline F(\tau)=\binom n2-F(\tau)$.

\begin{theorem}\label{negative}
  The function $G$ in~\eqref{G-patterns} is Mahonian, and
  $\overline G=G^c$. None of $G$, $G^r$, $G^c$ and $G^{rc}$ has a
  nonnegative real expression using open patterns of any length. Thus no combination
  of reversal or complementation of its patterns
  and complementation of its value gives such an expression. Moreover, $G$ cannot be
  expressed as a real linear combination of open patterns of length at most two.
\end{theorem}

\begin{proof}
Mahonicity follows from Lemma~\ref{G-mahonian}. If $F$ has a nonnegative
expression using open patterns and $\sigma$ is obtained from $\tau$ by deleting an endpoint
and standardizing, every pattern occurrence in $\sigma$ is also an occurrence
in $\tau$. Hence $F(\sigma)\leq F(\tau)$, regardless of the lengths of the
patterns in the expression. But
$$
G(231)=2,\qquad G(2314)=1,
$$
as is easily verified from the definition of $G$ in~\eqref{G-patterns}.
Deleting the last letter of $2314$ therefore increases $G$, so $G$ has no
nonnegative open expression.

It is straightforward to verify that $G$ agrees with inversions on all
permutations of lengths at most three.  To exclude real expressions of length at
most two, suppose that $G$ has such an expression and subtract inversions. The
difference is a 2-function~$T$ vanishing on all permutations of lengths one, two
and three.  Its value on the 1-permutation makes the coefficient of $(1)$ zero.
The value of $T$ on $12$ makes the coefficients of $(12)$ and $(1\dd2)$ sum to
zero, and its value on $21$ does the same for $(21)$ and $(2\dd1)$. $T$ must
therefore have the form
$$
T=u\bigl((1\dd2)-(12)\bigr)+v\bigl((2\dd1)-(21)\bigr).
$$
Its values on the 3-permutations $132$ and $231$ are $u$ and $v$, respectively,
so both coefficients vanish. This would make $G$ equal to inversions at every
length. But $G(2134)=2$, whereas $2134$ has just one inversion. Thus $G$ has no
open $2$-expression.

Finally, reversing or complementing all patterns in a nonnegative expression
gives another nonnegative expression. Both operations are their own
inverses. Thus a nonnegative expression for any of $G^r$, $G^c$ or $G^{rc}$
would give one for $G$, which we have excluded.

To include complementation of the value, we use the fact that
$G^c(\tau)=G(\tau^c)$.  Complementation exchanges descents and ascents, whose
comajor weights together sum to $\binom n2$, and replaces the last letter $\ell$
by $n+1-\ell$.  Thus~\eqref{G-comaj} gives
$$
G^c(\tau)=\binom n2-\comaj(\tau)-(n-1-\des(\tau))+\ell-1 =\binom
n2-G(\tau)=\overline G(\tau).
$$
Complementing the value therefore gives no additional functions beyond $G$,
$G^r$, $G^c$ and $G^{rc}$. This proves the theorem.
\end{proof}

The restriction to open patterns is essential. Substituting \eqref{crossings}
into $G=\comaj+(2\dd31)-(2\dd13)$ gives
\begin{equation}\label{G-anchored}
G=(21\dd3)+(31\dd2)+(32\dd1)+(2\dd1].
\end{equation}
The last term counts inversions ending at the last position and has value
$n-\ell$, where~$\ell$ is the last letter of the permutation. Thus $G$ has a
nonnegative integral $3$-expression when anchored patterns are allowed.
Deleting an endpoint can create occurrences of an anchored pattern by making an
interior position become the required endpoint. Thus a nonnegative combination
of anchored patterns need not be nonincreasing under endpoint deletion, and the
argument excluding a nonnegative open expression for $G$ does not apply
to~\eqref{G-anchored}.

If $k$ is the first letter, reverse complementation of~\eqref{G-comaj} gives
$G^{rc}=\maj-\des+k-1$, identifying $G^{rc}$ with the statistic $S_4$
in~\cite[Section 9]{fr}.

The five $3$-patterns in $G$ have another property worth noting, namely that no
nonzero real combination of them has an open $2$-expression.  To see this,
suppose such a combination has a $2$-expression using open patterns and compare
values on permutations of lengths two and three, obtaining relations among the
coefficients.  Evaluating also on $2134$ and $3142$ then forces all five
coefficients to be zero.

\section{Anchored patterns and longer patterns}\label{sec:endpoints}

The example $G$ shows why the endpoint convention matters. Once anchored
patterns are allowed, its negative coefficient can be removed without increasing
the lengths of the patterns. We now ask whether this is always possible for a
Mahonian $3$-function. The answer is no. The function below requires patterns of
length at least four in every nonnegative expression, even when the patterns are
allowed to be anchored. It nevertheless has a nonnegative integral
$4$-expression.

We retain the number of this function in the search records in
Section~\ref{sec:computations} and Appendix~\ref{app:signed}, and write
\begin{equation}\label{F46-patterns}
  \begin{aligned}
F_{46}={}&(21)-(1\dd23)+2\cdot(12\dd3)-(1\dd32)+(21\dd3)\\
        &{}-(2\dd31)+(23\dd1)+2\cdot(31\dd2).
      \end{aligned}
    \end{equation}
The proof has three parts. First, an identity relates $F_{46}$ to $G$ and the
first letter. With that letter fixed, the identity reverses a symmetric
Mahonian distribution, proving that $F_{46}$ is Mahonian. Next, six short
permutations give an inequality satisfied by every nonnegative $3$-expression
but violated by $F_{46}$. Finally, upgrading gives an explicit nonnegative
$4$-expression.

\subsection{Fixing the first letter}

For the distribution calculations, let $q$ be an indeterminate and write
$$
[m]_q=1+q+\cdots+q^{m-1},\qquad [m]_q!=\prod_{j=1}^m[j]_q,\qquad [0]_q!=1.
$$
The inversion generating polynomial on $\cls_m$ is $[m]_q!$.  Its coefficients
are symmetric, so
$$
q^{\binom m2}[m]_{q^{-1}}!=[m]_q!.
$$
We will use this symmetry with $m=n-1$.

\begin{lemma}\label{endpoint-distributions}
For every $1\leq k,\ell\leq n$,
$$
\begin{gathered}
  \sum_{\substack{\tau\in\clsn\\\tau_1=k}}q^{\inv(\tau)}
  =\sum_{\substack{\tau\in\clsn\\\tau_1=k}}q^{\comaj(\tau)}
  =q^{k-1}[n-1]_q!,\\
  \sum_{\substack{\tau\in\clsn\\\tau_n=\ell}}q^{\maj(\tau)} =q^{n-\ell}[n-1]_q!.
\end{gathered}
$$
\end{lemma}

\begin{proof}
Deleting a fixed first letter $k$ and standardizing removes exactly $k-1$
inversions and gives a bijection onto $\cls_{n-1}$. This proves the first
identity.

For comajor index, we prove
$$
\sum_{\substack{\sigma\in\cls_m\\\sigma_1=a}}
q^{\comaj(\sigma)}=q^{a-1}[m-1]_q!.
$$
The assertion holds when $m=1$. Delete the first letter $a$ and standardize,
letting $b$ be the first letter of the remaining permutation. An initial descent
contributes $m-1$ precisely when $b<a$. All other comajor weights are unchanged.
By induction, the required sum is therefore
$$
[m-2]_q!\left( q^{m-1}\sum_{b=1}^{a-1}q^{b-1} +\sum_{b=a}^{m-1}q^{b-1}\right)
=q^{a-1}[m-1]_q!.
$$
The two sums together supply consecutive powers from $q^{a-1}$ to $q^{a+m-3}$,
with an empty sum allowed at either extreme.

Reverse complementation sends permutations ending in $\ell$ to those beginning
in $n+1-\ell$ and satisfies $\comaj(\tau^{rc})=\maj(\tau)$. The last identity
follows.
\end{proof}

\begin{lemma}\label{G-first-letter}
For every $1\leq k\leq n$,
$$
\sum_{\substack{\tau\in\clsn\\\tau_1=k}}q^{G(\tau)} =q^{k-1}[n-1]_q!.
$$
Thus, on permutations beginning with $k$, the values of $G-(k-1)$ have the
inversion distribution on $\cls_{n-1}$.
\end{lemma}

\begin{proof}
Fix the first letter $k$ of $\tau$ and delete its last letter $\ell$.
The standardized remaining permutation $\sigma$ begins with $k-1$ if $\ell<k$,
and with $k$ if $\ell>k$. By the deletion description in
Lemma~\ref{G-mahonian}, $G(\tau)=\comaj(\sigma)+n-\ell$. For $n\geq2$,
Lemma~\ref{endpoint-distributions} gives
$$
\sum_{\tau_1=k}q^{G(\tau)} =[n-2]_q!\left( \sum_{\ell=1}^{k-1}q^{k-2+n-\ell}
  +\sum_{\ell=k+1}^{n}q^{k-1+n-\ell}\right).
$$
Again the exponents together run through consecutive integers, this time from
$k-1$ to $k+n-3$. This proves the assertion. The case $n=1$ follows from
$G(1)=0$.
\end{proof}

Reversing and complementing the patterns in~\eqref{crossings} gives a second
endpoint identity. If $k$ is the first letter, it is
\begin{equation}\label{first-crossing}
k-1=(21)+(31\dd2)-(13\dd2).
\end{equation}
Here and below, identities involving $n$, $k$ or $\ell$ are evaluated on an
$n$-permutation with first letter $k$ and last letter $\ell$.

Combining~\eqref{upgrading-noninv}, \eqref{crossings} and \eqref{first-crossing}
rewrites~\eqref{F46-patterns} as
$$
F_{46}=k-1+(12\dd3)+(31\dd2)+(23\dd1)+\des-n+\ell.
$$
To simplify the three middle patterns, replace $(31\dd2)$ by $(13\dd2)$.  The
resulting sum counts the letters strictly following each ascent.  It is
therefore $\binom n2-\comaj-\asc$, where $\asc$ counts ascents and equals
$n-1-\des$. The original sum minus the resulting sum is
$(31\dd2)-(13\dd2)=k-1-\des$. Hence
$$
(12\dd3)+(31\dd2)+(23\dd1)=\binom n2-\comaj+k-n,
$$
and substitution gives
\begin{equation}\label{F46-G}
F_{46}(\tau)=\binom{n-1}{2}+2(k-1)-G(\tau).
\end{equation}

For fixed $k$, Lemma~\ref{G-first-letter} says that $G-(k-1)$ has the inversion
distribution on $\cls_{n-1}$. Equation~\eqref{F46-G} replaces each of those
values by its difference from $\binom{n-1}{2}$ and then adds $k-1$.  The
symmetry of the inversion distribution consequently gives
\begin{equation}\label{F46-first-letter}
\sum_{\tau_1=k}q^{F_{46}(\tau)}=q^{k-1}[n-1]_q!.
\end{equation}
Summing over $k=1,\ldots,n$ proves that $F_{46}$ is Mahonian.

\subsection{Why three letters do not suffice}

For open patterns, deleting an endpoint supplied a simple necessary inequality
for nonnegative expressions. With prescribed endpoints, that argument no longer
applies. We instead use the following inequality involving six permutations,
which is straightforward to verify by brute-force calculation for each of the
116 patterns of length at most 3.

\begin{lemma}\label{six-value-obstruction}
For any nonnegative real $3$-expression $F$, allowing anchored patterns,
\begin{equation}\label{six-value-inequality}
  \begin{split}
F(123)+4F(1342)+F(1432)+2F(15423)\\
{}-F(12543)-2F(14523)\geq0.
\end{split}
\end{equation}
\end{lemma}

For $F_{46}$, the left-hand side of~\eqref{six-value-inequality} is
$1+4+0+2-3-6=-2$. By Lemma~\ref{six-value-obstruction}, $F_{46}$ therefore
cannot be expressed as a nonnegative real linear combination of patterns of
length at most three, even when anchored patterns are allowed.

\subsection{A nonnegative expression with four letters}

Upgrading each pattern on the left in the following identities and cancelling
common terms gives

$$
\begin{aligned}
  (2\dd13)-(21\dd3)
  &=(23\dd14)+(24\dd13)-(21\dd34)-(21\dd43),\\
  (23\dd1)-(2\dd31) &=(34\dd12)+(34\dd21)-(31\dd42)-(32\dd41).
\end{aligned}
$$
An occurrence of $(21\dd3)$ either ends at the last position, or can be extended
by the letter immediately following its last selected letter. Hence
$$
(21\dd3)=(21\dd3]+(21\dd34)+(21\dd43)+(31\dd42)+(32\dd41).
$$
Adding these three identities cancels four of the $4$-patterns and yields
\begin{equation}\label{four-letter-upgrading}
(2\dd13)-(2\dd31)+(23\dd1)
=(21\dd3]+(23\dd14)+(24\dd13)+(34\dd12)+(34\dd21).
\end{equation}
Let
\begin{equation}\label{common-Q}
Q=(21\dd3]+(31\dd2)+(23\dd14)+(24\dd13)+(34\dd12)+(34\dd21).
\end{equation}
Using~\eqref{upgrading-noninv} and~\eqref{first-crossing} in
\eqref{F46-patterns}, and then~\eqref{four-letter-upgrading}, gives
\begin{equation}\label{F46-positive}
F_{46}=[2\dd1)+(12\dd3)+Q.
\end{equation}
Every coefficient is one. Only two terms require an endpoint, namely
$[2\dd1)$ and $(21\dd3]$. We have proved the following result.

\begin{theorem}\label{four-necessary}
The function $F_{46}$ in~\eqref{F46-patterns} is Mahonian. It has a
$3$-expression using open patterns, but no nonnegative real
$3$-expression even when anchored patterns are allowed. It has the
nonnegative integral $4$-expression~\eqref{F46-positive}. Thus four is the
smallest possible maximum pattern length in a nonnegative expression for it.
\end{theorem}

If all patterns must be open, no nonnegative expression for $F_{46}$ exists at
any length. Indeed, $F_{46}(21)=1$ and $F_{46}(132)=0$, so deleting the first
letter of $132$ violates the necessary inequality used in the proof of
Theorem~\ref{negative}. Thus allowing longer patterns and allowing anchored
patterns play distinct roles in~\eqref{F46-positive}.

\subsection{The second example and its earlier equidistribution ingredient}

The other representative among the functions in Appendix~\ref{app:signed}
needing four letters when anchored patterns are allowed is
\begin{equation}\label{F44-patterns}
  \begin{aligned}
F_{44}={}&(21)+(12\dd3)-(1\dd32)+(21\dd3)\\
        &{}-(2\dd31)+(23\dd1)+2\cdot(31\dd2).
      \end{aligned}
    \end{equation}
It differs from $F_{46}$ by $(1\dd23)-(12\dd3)$. An analogous upgrading calculation gives
\begin{equation}\label{F44-positive}
F_{44}=[2\dd1)+(1\dd23)+Q.
\end{equation}
Its Mahonicity follows from the symmetry of the inversion distribution and a
refinement of a known Euler--Mahonian result.  We spell out the refinement
because equidistribution without fixing the first letter would not suffice.

We use Liu's convention for the Mahonian statistic $\mak$~\cite{liu}, with the
pattern expression
$$
\mak=(21)+(1\dd32)+(2\dd31)+(32\dd1).
$$
Liu's Theorem~2.2 in~\cite{liu} states, in particular, that $(\des,\mak)$ and
$(\des,\maj)$ are equidistributed on permutations with a fixed set of
right-to-left minimum values. Here a right-to-left minimum is a letter smaller
than every letter following it, with the last letter included.  Liu's definition
of $\mak$ agrees with the expression above. A descent bottom is the smaller
letter in a descent. The sum of descent bottom values is
$(21)+(1\dd32)+(32\dd1)$. Liu's additional term counts, for each letter $x$, the
maximal decreasing contiguous blocks to its right whose largest letter is
greater than $x$ and whose smallest letter is smaller than $x$. Each such block
has exactly one descent from above $x$ to below $x$, so this term counts
$(2\dd31)$.

\begin{lemma}\label{mak-first-letter}
For every $1\leq k,\ell\leq n$,
$$
\begin{gathered}
  \sum_{\substack{\tau\in\clsn\\\tau_1=k}}
  q^{\mak(\tau)-\des(\tau)}=[n-1]_q!,\\
  \sum_{\substack{\tau\in\clsn\\\tau_n=\ell}} q^{\mak(\tau)}=q^{n-\ell}[n-1]_q!.
\end{gathered}
$$
\end{lemma}

\begin{proof}
  The largest right-to-left minimum value in a permutation is its last
  letter. Summing Liu's identity over all such sets with largest element $\ell$
  shows that $(\des,\mak)$ and $(\des,\maj)$ are equidistributed with last
  letter $\ell$ fixed. Lemma~\ref{endpoint-distributions} gives the asserted
  last-letter formula for $\mak$.

  Reverse complementation changes that last letter into the first letter
  $n+1-\ell$, preserves descents, and satisfies
$$
\maj(\tau^{rc})=n\des(\tau)-\maj(\tau),\qquad
\mak(\tau^{rc})=n\des(\tau)-\mak(\tau).
$$
For major index, each descent position $i$ becomes $n-i$. For $\mak$, adding its
pattern expression to its reverse complement gives twice $(21)$ and all six open
one-dash 3-patterns whose two-letter block is decreasing.  Each descent is
therefore counted $2+(n-2)=n$ times.

For each fixed number $d$ of descents, the equidistribution of $\mak$ and $\maj$
implies that of $nd-\mak$ and $nd-\maj$.  The last-letter result thus implies
that $(\des,\mak)$ and $(\des,\maj)$ are equidistributed with the first letter
fixed as well. Subtracting descents gives
$$
\sum_{\tau_1=k}q^{\mak(\tau)-\des(\tau)}
=\sum_{\tau_1=k}q^{\maj(\tau)-\des(\tau)}.
$$
Delete the first letter of $\tau$ and standardize to obtain $\sigma$.  Each
surviving descent moves one position to the left, and an initial descent, if
present, disappears. Hence $\maj(\tau)-\des(\tau)=\maj(\sigma)$.  For fixed $k$,
deletion is a bijection onto $\cls_{n-1}$, so the last sum is $[n-1]_q!$.
\end{proof}

The identities used for $F_{46}$ also give
\begin{equation}\label{F44-mak}
F_{44}(\tau)=\binom{n-1}{2}+k-1
             -\bigl(\mak(\tau)-\des(\tau)\bigr).
           \end{equation}
For example, this follows from~\eqref{F46-G}, the relation
$F_{44}-F_{46}=(1\dd23)-(12\dd3)$, and
$$
G+(12\dd3)-(1\dd23)=\mak-\des+k-1,
$$
which is another form of~\eqref{upgrading-noninv} and
\eqref{first-crossing}. Lemma~\ref{mak-first-letter} and symmetry of the
inversion distribution now give
$$
\sum_{\tau_1=k}q^{F_{44}(\tau)}=q^{k-1}[n-1]_q!.
$$
Summing over $k$ proves that $F_{44}$ is Mahonian. The reverse complements
$F_{61}=F_{44}^{rc}$ and $F_{59}=F_{46}^{rc}$ are therefore Mahonian too.  The
following inequality excludes a nonnegative real $3$-expression for $F_{44}$,
even allowing anchored patterns. Like Lemma~\ref{six-value-obstruction}, it is
verified by evaluating each of the 116 patterns of length at most three.

\begin{lemma}\label{five-value-obstruction}
For any nonnegative real $3$-expression $F$, allowing anchored patterns,
\begin{equation}\label{five-value-inequality}
2F(1342)+F(13542)-F(14532)-F(31452)+F(31542)\geq0.
\end{equation}
\end{lemma}

For $F_{44}$, the five values in this order are $1,1,2,5,3$, so the left-hand
side is $2+1-2-5+3=-1$. Reverse complementation gives the same impossibility for
$F_{61}$. Their nonnegative integral $4$-expressions are provided
by~\eqref{F44-positive} and its reverse complement.

\subsection{The five further classes in the one-dash search}
\label{sec:remaining-classes}

The nonnegative anchored expressions in Appendix~\ref{app:signed} also give
short proofs for the five classes represented by entries 38, 39, 40, 45 and 48.
These expressions follow from the upgrading and endpoint identities, so the
proofs apply at every length. As before, $k$ and $\ell$ denote the first and
last letters. Let $B=\binom n2$ and $b=\binom{n-1}2$.

\begin{proposition}\label{F45-mahonian}
The function $F_{45}$ is Mahonian.
\end{proposition}

\begin{proof}
Its expression is
$$
F_{45}=[2\dd1)+(1\dd23)+(2\dd13)+(3\dd12).
$$
The three open patterns count each ascent at position $i$ in a permutation
exactly $i-1$ times, once for each earlier letter. Thus
$$
F_{45}(\tau)=k-1+\sum_{i\text{ an ascent of }\tau}(i-1).
$$
Deleting the first letter and standardizing gives a permutation $\sigma$, and
turns the sum into the sum of its ascent positions. This sum equals
$\maj(\sigma^c)$ and is therefore Mahonian. For fixed $k$, deletion is a
bijection onto $\cls_{n-1}$, so the generating polynomial is $q^{k-1}[n-1]_q!$.
Summing over $k$ proves Mahonicity.
\end{proof}

\begin{proposition}\label{F40-F48-mahonian}
The functions $F_{40}$ and $F_{48}$ are Mahonian.
\end{proposition}

\begin{proof}
The calculation preceding~\eqref{F46-G} gives
$$
F_{40}=[2\dd1)+(12\dd3)+(23\dd1)+(31\dd2) =b+2(k-1)-\comaj.
$$
Upgrading noninversions gives
$$
(12\dd3)+(21\dd3)+(13\dd2)=B-\inv-\asc.
$$
Replacing $(13\dd2)$ by $(31\dd2)$ adds $k-1-\des$ by
\eqref{first-crossing}. Since $\asc+\des=n-1$, we obtain
$$
F_{48}=[2\dd1)+(12\dd3)+(21\dd3)+(31\dd2) =b+2(k-1)-\inv.
$$
For fixed $k$, Lemma~\ref{endpoint-distributions} says that both $\comaj-(k-1)$
and $\inv-(k-1)$ have the inversion distribution on $\cls_{n-1}$. Replacing a
value $x$ by $b-x$ preserves that distribution.  Consequently both $F_{40}$ and
$F_{48}$ have generating polynomial $q^{k-1}[n-1]_q!$ on permutations beginning
in $k$. Summing over $k$ proves Mahonicity.
\end{proof}

\begin{proposition}\label{F38-mahonian}
The function $F_{38}$ is Mahonian.
\end{proposition}

\begin{proof}
We use entry 51, which is in the same symmetry class and has an inversion
term anchored at the last position. In fact,
$F_{51}=\overline{F_{38}^r}$, as recorded in Appendix~\ref{app:signed}.
From~\eqref{common-Q} and
\eqref{four-letter-upgrading},
$$
F_{44}-F_{38}=(2\dd13)-(2\dd31)=\des-n+\ell.
$$
Equation~\eqref{F44-mak} therefore gives $F_{38}=B+k-\ell-\mak$.  The
expressions for entries 38 and 51 differ only in their anchored inversion
terms. Replacing $k-1$ by $n-\ell$ gives
$$
F_{51}=(2\dd1]+(1\dd23)+(23\dd1)+(31\dd2) =B+n+1-2\ell-\mak.
$$
For fixed $\ell$, Lemma~\ref{mak-first-letter} says that $\mak-(n-\ell)$ has the
inversion distribution on $\cls_{n-1}$.  Since
$$
F_{51}=n-\ell+\bigl(b-(\mak-(n-\ell))\bigr),
$$
its generating polynomial on permutations ending in $\ell$ is
$q^{n-\ell}[n-1]_q!$. Summing over $\ell$ proves Mahonicity for $F_{51}$ and
hence for $F_{38}$.
\end{proof}

\begin{proposition}\label{F39-mahonian}
The function $F_{39}$ is Mahonian.
\end{proposition}

\begin{proof}
The case $n=1$ is immediate, so assume $n\geq2$.
Its expression differs from that of $F_{45}$ by
$(2\dd31)-(2\dd13)=n-\ell-\des$. Since the sum of ascent positions is
$B-\maj$, the formula for $F_{45}$ gives
$$
F_{39}=B-(\maj+\ell-k).
$$
We show that $\maj+\ell-k$ is Mahonian. Cyclically increase every letter by one,
sending $n$ to $1$. The quantity $\maj+\ell$ is constant on each orbit.  If $n$
is at position $j<n$, the descent at $j$ disappears and a descent at $j-1$
appears when $j>1$. Thus the major index drops by one, while the last letter
increases by one. If $n$ is last, the major index increases by $n-1$ and the
last letter drops by $n-1$.

Each orbit has a unique representative $\sigma n$, with
$\sigma\in\cls_{n-1}$. On this orbit, $\maj+\ell=\maj(\sigma)+n$, while $k$
takes every value from $1$ to $n$. Hence the orbit contributes
$q^{\maj(\sigma)}[n]_q$ to the generating polynomial of $\maj+\ell-k$.  Summing
over $\sigma$ gives $[n]_q!$. Complementation of the value now proves that
$F_{39}$ is Mahonian.
\end{proof}

\section{Computations and further questions}\label{sec:computations}

We first describe the finite search in the family consisting of $(21)$ plus
one-dash $3$-patterns, and the subsequent search for nonnegative expressions
allowing anchored patterns. We then report the search for nonnegative
$4$-expressions using open patterns. For Mahonian functions admitting
nonnegative real open $d$-expressions, Theorem~\ref{thm-main} gives nonnegative
integer coefficients, and its proof gives fixed numbers of patterns of each
length after upgrading.  For Mahonian functions expressible as $(21)$ plus a
real combination of the twelve open one-dash $3$-patterns, Lemma~\ref{onegap}
allows us to use integer coefficients.  The identities and evaluations on short
permutations described below then make the search finite without imposing an
arbitrary bound on the coefficients.  The distinction between the functions
being searched and the expressions allowed to represent them will be kept
explicit throughout.

\subsection{Number of descents plus one-dash  $3$-patterns}\label{sec:three-search}

We consider functions expressed as $(21)$ plus a real combination of the twelve
open $3$-patterns with one internal dash. This includes the example $G$, but
does not include every combination of patterns of length at most three. Within
this family, the coefficient of $(21)$ must be one for the function to be
Mahonian on $\cls_2$. Reversing all patterns takes care of the corresponding
family with $(12)$ in place of $(21)$.

It suffices to search integer coefficients, since subtracting $(21)$ from a
Mahonian function in this family leaves an integer-valued combination of the
twelve 3-patterns with one internal dash.  Lemma~\ref{onegap} gives an
expression for the same function with integer coefficients, even if the original
coefficients were arbitrary real numbers. The parametrization below proves more
directly that, after eliminating $(1\dd23)$ and $(2\dd31)$ using the identities
below, the remaining coefficients are integers whenever the ten values used to
determine them are integers. Thus the enumeration also covers every real
expression passing the finite tests, without assuming integrality at untested
lengths.

To see why only finitely many functions need be considered, we first use the
identities
$$
\begin{aligned}
  (1\dd23)+(1\dd32)+(2\dd13)&=(12\dd3)+(13\dd2)+(21\dd3),\\
  (2\dd31)+(3\dd12)+(3\dd21)&=(23\dd1)+(31\dd2)+(32\dd1)
\end{aligned}
$$
to make the coefficients of $(1\dd23)$ and $(2\dd31)$ zero, by writing each as a
combination of the others in its identity, which doesn't change the function.
We are then left with ten of the twelve $3$-patterns with one internal dash.

Evaluation on a permutation of length three determines the sum of the two
coefficients having that underlying permutation, after subtracting the
contribution of $(21)$. Once these six sums and the two zero coefficients have
been fixed, four coefficients remain to be determined.  Take the four remaining
coefficients to be those of $(1\dd32)$, $(2\dd13)$, $(3\dd12)$ and $(3\dd21)$,
in that order. Their sums with the coefficients of $(13\dd2)$, $(21\dd3)$,
$(31\dd2)$ and $(32\dd1)$, respectively, have already been determined by the
values on 3-permutations. Increasing one of the four remaining coefficients by
one therefore requires decreasing its paired coefficient by one.  The resulting
change in the function is the difference of the two patterns.

For example, increasing the coefficient of $(1\dd32)$ by $x$ requires decreasing
the coefficient of $(13\dd2)$ by $x$, since their sum is fixed.  The function
therefore changes by $x\bigl((1\dd32)-(13\dd2)\bigr)$. On $1243$, the first
pattern occurs twice and the second once, so the value changes by $x(2-1)=x$.
For fixed values on the six 3-permutations, first set the four free coefficients
to zero and determine their paired coefficients from the six sums. This gives a
starting expression with integer coefficients whenever the six prescribed values
are integers.

Starting from this expression, let the four free coefficients change by
$x_1,x_2,x_3,x_4$, respectively, while their paired coefficients change by the
opposite amounts. The function then changes by
$$
x_1\bigl[(1\dd32)-(13\dd2)\bigr] +x_2\bigl[(2\dd13)-(21\dd3)\bigr]
+x_3\bigl[(3\dd12)-(31\dd2)\bigr] +x_4\bigl[(3\dd21)-(32\dd1)\bigr].
$$
Evaluating these four differences on $1243$, $2134$, $3142$, $3241$ shows that
the corresponding values change by $x_1,-x_2,-x_3,-x_4$, respectively.

Thus, after subtracting the contributions already determined by the six
coefficient sums, each of these four values determines one remaining
coefficient. Integer values give integer coefficients. Bounded values on these
short permutations therefore make the search finite, without our having to
impose a bound on the coefficients themselves.

There are 180 possible assignments of the Mahonian multiset of values
$\{0,1,1,2,2,3\}$ to the six permutations in $\cls_3$.  Each of the values on
$1243$, $2134$, $3142$ and $3241$ must lie in $\{0,1,\ldots,6\}$, since this is
the range of the inversion number on $\cls_4$.  It therefore sufficed to examine
$180\cdot7^4=432,180$ possibilities. Of these, 177 have the Mahonian
distribution through length four and 65 through length five.  The other 112
first failed at length five.

All 65 survivors are Mahonian, as the identifications below and the proofs in
Section~\ref{sec:endpoints} establish. Thus five is the sharp testing bound for
this signed family. It is also the sharp bound for nonnegative open
$3$-expressions, by the search in~\cite{bsgp} and the Mahonicity proofs there
and in~\cite{fz}.

Of the 65 survivors, 27 have nonnegative $3$-expressions using open patterns and
represent the fourteen classes in Table~1 of~\cite{bsgp} under reversal and
complementation. Complementation of the value accounts for another fourteen
functions. The remaining 24 form twelve pairs under reverse complementation, or
ten classes when complementation of the value is also allowed. Within the
displayed family, reversal or complementation alone changes the values on $12$
and $21$, so only their composition can identify two entries without also
complementing the value.

The 24 expressions and their identifications are in Appendix~\ref{app:signed}.
Three classes were already proved Mahonian in~\cite{fr}. The statistics
$S_2,S_3,S_4$ of~\cite[Conjecture 11]{bsgp} are entries 12, 05 and 04,
respectively. Their classes are $(12,24)$, $(02,05)$ and $(03,04)$.  These are
identities of functions. Substitute $k-1=(21)+(31\dd2)-(13\dd2)$ for their
first-position-anchored inversion term and use~\eqref{upgrading-noninv} to
obtain the expressions in Appendix~\ref{app:signed}.  In particular, entry 04 is
$G^{rc}$.

Section~\ref{sec:endpoints} proves Mahonicity for the seven classes represented
by 38, 39, 40, 44, 45, 46 and 48. The classes represented by 44 and 46 are
$\{44,47,58,61\}$ and $\{46,59\}$, respectively.
Section~\ref{sec:remaining-classes} handles the other five classes.  Thus all 24
entries in Appendix~\ref{app:signed}, and all 65 survivors, are proved
Mahonian. The endpoint comparisons in Appendix~\ref{app:signed} show that none
of the 24 has a nonnegative expression of any length using open patterns.

In making these identifications we compare functions, not just their
distributions. The identities~\eqref{upgrading-id-3-patts}
and~\eqref{upgrading-noninv} arising from upgrading verify these identifications
directly.  Alternatively, Corollary~\ref{equality} with $d=3$ shows that the
one-dash parts are equal as functions once their values agree through length
four. When a symmetry changes the common term $(21)$, upgrading puts the
expressions in a form to which the same comparison applies. Thus the
identifications hold at every length, independently of how far Mahonicity has
been tested.

\subsection{Allowing anchored patterns in the resulting expressions}
\label{sec:endpoint-search}

We next kept these same 65 functions as targets, but allowed anchored patterns
in the expressions sought for them. There are 29 open patterns of length at most
three with all placements of internal dashes. Each has four endpoint choices,
giving 116 allowed patterns. For length at most four there are
$4(1+4+24+192)=884$ choices. No assumption of integral coefficients was made
when seeking a nonnegative expression.

A finite evaluation matrix can rule out such an expression, but agreement on its
rows alone does not prove an identity at every length. We therefore certified
successful expressions by exact global identities. Besides ordinary upgrading,
we use its endpoint versions. For example,
$$
(2\dd1)=[2\dd1)+(13\dd2)+(23\dd1)+(32\dd1).
$$
An occurrence either starts at the first position or can be extended by the
letter immediately preceding its first selected letter. There is an analogous
identity at the last position. These identities remain valid with other endpoint
requirements retained.

The search uses these identities to find candidate nonnegative expressions.
Their coefficients and the coefficients of the identities are then converted to
rational numbers and checked exactly. A successful certificate is an exact
linear combination of the upgrading identities whose cancellation leaves the
target minus its proposed expression. Thus it proves equality on every
permutation. The linear programming calculations guide the search but do not
supply the final logical justification.

For failure at a prescribed pattern length, the certificate has a different
form. It is a rational linear combination of evaluations, nonnegative on every
allowed pattern but negative on the target. Such an inequality excludes all
nonnegative real expressions using the allowed
patterns. Lemma~\ref{six-value-obstruction} is a short example, involving only
six permutations.

Of the 65 Mahonian functions, 53 have certified nonnegative integral
$3$-expressions when anchored patterns are allowed. The other twelve require
length four. Eight of these are $\overline{H^r}$ and $\overline{H^c}$, where $H$
runs over entries 1--4 of Table~1 in~\cite{bsgp}. Exact evaluation certificates
exclude nonnegative real $3$-expressions for these eight functions.  Among the
24 entries in Appendix~\ref{app:signed}, twenty have nonnegative integral
$3$-expressions.  Each is a sum of three open one-dash $3$-patterns and one
inversion pattern with a prescribed endpoint, all with coefficient one. The
remaining four are 44, 46, 59 and 61. Exact evaluation certificates exclude
nonnegative real $3$-expressions for them, while \eqref{F44-positive},
\eqref{F46-positive} and their reverse complements give nonnegative integral
$4$-expressions.

A short obstruction illustrates why value complementation can require length
four even for a function obtained from the earlier nonnegative classification.
Let $H=(21)+2\cdot(13\dd2)+(2\dd13)$, entry 1 of Table~1 in~\cite{bsgp}, and let
$T=\overline{H^r}$. Every pattern $P$ of length at most three, allowing anchored
patterns, satisfies
$$
P(23451)\leq4P(2341).
$$
Indeed, each occurrence misses at least one of the first four letters.  Deleting
such a letter preserves the occurrence and its adjacency and endpoint
requirements, and each deletion standardizes to $2341$. Summing over the four
deletions proves the inequality. It therefore holds for every nonnegative real
$3$-expression, whereas $T(2341)=0$ and $T(23451)=1$.

\begin{theorem}\label{family-four}
Let $F$ be expressible as $(21)$ plus a real linear combination of the twelve
open $3$-patterns with one internal dash. Then $F$ is Mahonian if and only if
it has the Mahonian distribution at every length up to five. There are exactly
65 such functions. Each has a nonnegative integral expression using patterns
of length at most four, allowing anchored patterns. The testing bound five
and the representation bound four are both sharp.
\end{theorem}

\begin{proof}
The exhaustive search in Section~\ref{sec:three-search} leaves exactly 65
functions after the tests through length five. The preceding identifications
with known statistics and the proofs in Section~\ref{sec:endpoints} establish
Mahonicity for every survivor. Conversely, every Mahonian function passes these
tests. The 112 functions that pass through length four and fail at length five
show that five cannot be reduced.

For each of the 65 functions, an exact upgrading certificate verifies a
nonnegative integral expression of length at most four. The accompanying
computational supplement contains the enumeration and the certificates, with a
verifier using rational arithmetic. Theorem~\ref{four-necessary} shows that
three does not suffice.
\end{proof}

This does not classify all real Mahonian $3$-functions, since contiguous
$3$-patterns were not included as independent terms in the searched family.
Lemma~\ref{no-classical-triples} below excludes fully dashed triples from every
open $3$-expression for a Mahonian function, even with signed coefficients.

Although all three symmetry operations preserve Mahonicity, complementation of
the value need not preserve the existence of a nonnegative
$d$-expression. Reversal and complementation of patterns do preserve this
property, since they merely transform each pattern without changing its
coefficient or length. In contrast, entries 44 and 61 have no nonnegative
$3$-expression even allowing anchored patterns, whereas entries 47 and 58 in the
same symmetry class do have such expressions.

\subsection{Nonnegative combinations of 4-patterns}

In this subsection, all expressions and comparisons use only open patterns. For
nonnegative $4$-functions, Theorem~\ref{thm-main} and its proof give a
particularly concrete starting point. Up to reversal, every such Mahonian
function has an expression consisting of $(21)$, three contiguous 3-patterns,
and twelve 4-patterns with one internal dash, with repetitions allowed. The
distribution on $\cls_3$ leaves eighteen choices for the three contiguous
patterns, or ten choices up to reverse complementation. We searched all ten
cases, requiring the Mahonian distribution successively at lengths four through
nine.

Here is an explicit way to enumerate the candidates. Fix the shorter part
$H$, consisting of $(21)$ and the three contiguous patterns. For each
$\tau\in\cls_4$, let $c_{\tau,1},c_{\tau,2},c_{\tau,3}$ be the nonnegative
integer multiplicities of the three patterns obtained by placing one dash
in $\tau$. Then
$$
F(\tau)=H(\tau)+c_{\tau,1}+c_{\tau,2}+c_{\tau,3}.
$$
Process the 24 permutations in lexicographic order. Choose each value $F(\tau)$
from $0,\ldots,6$, using the required Mahonian multiplicities $1,3,5,6,5,3,1$,
and distribute $F(\tau)-H(\tau)$ among the three multiplicities in every
possible way. Reject a choice if this difference is negative or a required value
has already been used too often.  For example, if $H(\tau)=2$ and the chosen
value is $3$, the possible triples are $(1,0,0),(0,1,0),(0,0,1)$. Retain only
assignments with $\sum_{\tau,i}c_{\tau,i}=12$, then test the resulting
expressions at each successive length, discarding an expression at its first
failure.  This enumerates the multiplicities rather than ordered lists of twelve
patterns, so rearrangements are not counted again.

There are 4,161 surviving expressions through length six and 3,865 through
length seven, so 296 first failed at length seven. These counts refer to the ten
chosen shorter parts and their multiplicity assignments, before identifying
different expressions for the same function. The latter expressions define 1,858
distinct functions, forming 1,487 classes under reversal and
complementation. Fourteen classes are those already having nonnegative
$3$-expressions. Removing them leaves 1,473 classes, all of which also pass the
tests at lengths eight and nine.

At this point there are two distinctions to make. We can identify further
functions by complementing their values, as in the 3-function search. Also, a
function that needs 4-patterns in a nonnegative expression might still have a
shorter expression with negative coefficients.  The following counts keep track
of both distinctions.

\begin{table}[htbp]
\centering
\begin{tabular}{lrr}
\toprule
 & Reversal and & Also complementing\\
 & complementation & the value\\
\midrule
All surviving functions & 1,487 & 1,341\\
No shorter nonnegative expression & 1,473 & 1,328\\
No shorter real expression & 1,472 & 1,327\\
\bottomrule
\end{tabular}
\captionsetup{skip=2ex}
\caption{Classes of surviving nonnegative 4-functions under reversal and
  complementation of patterns, and under these operations together with
  complementation of the value. All surviving functions have the Mahonian
  distribution through length nine. The last two rows exclude functions
  admitting a nonnegative $3$-expression or any real $3$-expression,
  respectively. All these expressions use open patterns.}
\label{tab:four-functions}
\end{table}

The difference between the last two rows is a single class represented by
$$
E=(2\dd1)+(312)-(321).
$$
This $3$-function has a nonnegative integral $4$-expression but no nonnegative
real $3$-expression using open patterns.  We show in
Appendix~\ref{app:E-bijection} that $E$ is Mahonian.  It is outside the family
searched in Section~\ref{sec:three-search}.

These representation assertions have short explanations independent of the large
search. Upgrade inversions as in~\eqref{upgrading}, and upgrade each of the
three resulting one-dash $3$-patterns once more. Their contiguous terms are
$(231)$, $(321)$ and $(312)$. The negative $(321)$ in $E$ cancels, leaving
$(21)+(231)+2\cdot(312)$ together with twelve one-dash $4$-patterns, all with
nonnegative integer coefficients.

To see that $E$ lies outside the searched family, suppose otherwise and subtract
inversions, which belong to that family by~\eqref{upgrading}. Then $(312)-(321)$
would be a real combination of one-dash $3$-patterns. Its alternating endpoint
difference on every $4$-permutation is zero, since a contiguous triple cannot
use both endpoints. Lemma~\ref{path-values} would make every complete path sum
zero. The proof of Corollary~\ref{equality} would then make the function
identically zero, contradicting its value one on $312$.

Finally, suppose that $E$ had a nonnegative real $3$-expression using open
patterns.  The patterns $(312)$ and $(321)$ have the same mean at every length,
so $E$ has the Mahonian mean $\binom n2/2$.  The weight and upgrading arguments
in the proof of Theorem~\ref{thm-main} use only this mean and nonnegativity.
They therefore give an expression for $E$ consisting of contiguous patterns of
length less than three and one-dash $3$-patterns.  Since $E(1)=E(12)=0$ and
$E(21)=1$, the contiguous part must be $(21)$. This would put $E$ in the family
just excluded, a contradiction.  Among the surviving nonnegative open
$4$-functions, $E$ represents the only class admitting a real open
$3$-expression but no nonnegative open $3$-expression. Unlike every function
listed in Appendix~\ref{app:signed}, $E$ admits a nonnegative open expression.
In checking for shorter real expressions, we allowed all 29 open patterns of
lengths at most three, with every placement of internal dashes.

None of the classes in the last two rows is obtained from a function in Table~1
of~\cite{bsgp}, or from $G$, by the three symmetries. One class in the last row
is already known to be Mahonian. It contains the statistic $\dagstat$ in
Section~6 of~\cite{bsgp}. Removing it leaves 1,326 classes whose Mahonicity is
not established here. Some may, of course, have appeared elsewhere in another
form.

As in the 3-function search, the equality tests used for these counts certify
equality at every length. For the comparisons under symmetry, each expression
and its transforms can be written using contiguous patterns of length at most
three and 4-patterns with one internal dash.  The coefficients of the shorter
patterns in a difference are determined successively by its values at lengths
less than four. Once these vanish, Corollary~\ref{equality} with $d=4$ shows
that agreement through length six proves equality as functions.

To allow arbitrary shorter real expressions, we also used the evaluation matrix
whose columns are all patterns of lengths at most three, with every placement of
internal dashes, followed by the one-dash 4-patterns. These give $1+4+24=29$
shorter columns and $24\cdot3=72$ longer columns. Already the rows indexed by
permutations of lengths at most five suffice.  Exact row reduction modulo the
prime $1{,}000{,}003$ gives rank 75.  Thus some $75\times75$ submatrix has
determinant nonzero modulo this prime. Its determinant is therefore also nonzero
over $\mathbb Q$, so the rank over $\mathbb Q$ is at least 75.

For the reverse inequality, choose one upgrading relation for each of the two
dashed 2-patterns and each of the twelve one-dash 3-patterns, and add the twelve
internal-vertex relations of the digraph $\cld_4$. These 26 relations hold on
every permutation and are independent. Indeed, in a linear dependence, the
coefficients of the dashed 2-patterns first force the multipliers of their two
relations to vanish. The one-dash 3-patterns then force the next twelve
multipliers to vanish. For the remaining vertex relations, let $h_v$ be the
multiplier at $v$, with $h_{\source}=h_{\sink}=0$.  The coefficient on an edge
from $u$ to $v$ is $h_u-h_v$. Its vanishing makes the multipliers equal along
every edge, and hence zero, since every vertex is reachable from $\source$.

The matrix therefore has rank exactly $101-26=75$, and these global relations
span its kernel. Every relation found by evaluation through length five
consequently holds at every length. This justifies excluding all shorter real
expressions in the last row of the table, including expressions outside the form
supplied by Theorem~\ref{thm-main}.

\subsection{How far must one test?}\label{sec:finite-tests}

For fixed $d$, some finite testing bound exists even for arbitrary real
coefficients and anchored patterns. The following observation also clarifies the
questions about representation lengths below.

\begin{proposition}\label{finite-mahonian-family}
For each $d\geq1$, there are only finitely many Mahonian $d$-functions, allowing
anchored patterns and real coefficients. There is a number $N(d)$ such that
every real $d$-function, allowing anchored patterns, that has the Mahonian
distribution through length $N(d)$ is Mahonian.
\end{proposition}

\begin{proof}
The allowed patterns span a finite-dimensional vector space of functions.
Evaluation on all permutations separates its elements, so finitely many
permutation evaluations already determine a function in this space. At a
permutation of length~$n$, a Mahonian function takes an integer value between
$0$ and $\binom n2$. There are only finitely many possible assignments of
these values to the determining permutations, proving the first assertion.

Let $m$ be the largest length of a determining permutation. Only finitely many
functions can pass the Mahonian tests through length $m$. Each of these that is
not Mahonian fails at some finite length. Taking the maximum of $m$ and those
first failing lengths gives $N(d)$.
\end{proof}

This argument does not give an explicit testing bound. We next consider a
specific proposed bound for nonnegative expressions using open patterns.

We call a $d$-expression \emph{strict} if at least one pattern of length $d$ has
a nonzero coefficient. For a nonnegative expression, this coefficient is
necessarily positive.  For the remainder of this subsection, we consider only
strict nonnegative integer $d$-expressions using open patterns.

The searches detailed above suggest that short permutations may suffice to
detect failure of Mahonicity in a nonnegative pattern function. For the
nonnegative $3$-function search, the search in~\cite{bsgp} leaves precisely
Table~1 by length five, and all its entries are now known to be Mahonian. Some
rejected combinations first fail at length five, so length four would not
suffice. A small witness is
$$
W=(21)+(2\dd13)+2\cdot(3\dd12).
$$
It has the Mahonian distribution through length four, but
$W(53412)=W(54123)=10$, whereas a Mahonian distribution attains ten only on one
permutation of length~5.  For the $4$-functions considered here, the last
failures occurred at length seven, including some expressions that passed
through length six. No survivor fails at length eight or nine.

The lengths five and seven are $2d-1$ for $d=3$ and $d=4$, respectively.  Before
asking whether this bound suffices in general, we explain why these tests
already force the correct mean at every length. This also justifies restricting
the nonnegative searches to expressions consisting of contiguous patterns of
lengths less than $d$ and patterns of length $d$ with one internal dash.

Let $d\geq2$. A pattern of length $k\leq d$ with $b$ contiguous blocks has mean
$$
\frac1{k!}\binom{n-k+b}{b}
$$
on $\clsn$ for $n\geq k$, by~\cite[Proposition 4]{bsgp}. This is a polynomial in
$n$ of degree $b\leq d$. It also gives the correct value when $n=d-1$ and $k=d$,
since then $\binom{b-1}{b}=0$. Thus the mean of any $d$-expression agrees with a
polynomial of degree at most $d$ for $n\geq d-1$. If the expression passes the
Mahonian tests through length $2d-1$, this polynomial agrees with $\binom n2/2$
at the $d+1$ values
$$
d-1,d,\ldots,2d-1,
$$
and hence agrees identically. The smaller lengths have already been tested.  For
a nonnegative expression, the weight and upgrading arguments therefore give the
same form as in the proof of Theorem~\ref{thm-main}.

In particular, every nonnegative integer $4$-expression passing through length
seven is covered, up to symmetry and equality of functions, by the search
above. Given the exhaustive search and the tests through length nine, a
counterexample for $d=4$ must be among its survivors and first fail at length
ten or later.

For $d=2$, the tests through length three do suffice. The tests at lengths one
and two leave a single pattern among $(12),(21),(1\dd2),(2\dd1)$, because the
coefficients are nonnegative integers. The test at length three excludes the two
contiguous patterns, leaving $(2\dd1)$, the number of inversions, or its
complement, both Mahonian.  For $d=1$, every strict nonnegative integer
expression is a positive multiple of $(1)$ and therefore fails the first test.

\begin{question}
  Let $d\geq1$, and let $F$ have a strict nonnegative integer $d$-expression
  using open patterns.  If $F$ has
  the Mahonian distribution on $\clsn$ for every $n\leq2d-1$, must $F$ be
  Mahonian?
\end{question}

The bound $2d-2$ in Lemma~\ref{onegap} and Corollary~\ref{equality} concerns
integer expressions and equality of functions. Those results do not determine a
distribution from its values at short lengths, and so do not answer this
question.

Allowing real coefficients in the question gives an equivalent problem.  For
$d\geq2$, passing the tests through length $2d-1$ forces the Mahonian mean at
every length, as above, and supplies the integer values through length $2d-2$
needed by the proof of Theorem~\ref{thm-main}. Thus the function has a
nonnegative integral open $d$-expression. Its reduced form has total coefficient
$d!/2$ on the length-$d$ patterns, so it is still strict. For $d=1$, every
strict nonnegative real expression fails the first test.

\subsection{Removing negative coefficients beyond the searched family}

Theorem~\ref{family-four} answers the representation question for $(21)$ plus
one-dash $3$-patterns, but leaves two enlargements to consider. First, an open
$3$-expression may also contain contiguous $3$-patterns. Second, the starting
expression itself may prescribe endpoints. Neither enlargement is covered by the
preceding search.  Fully dashed triples, however, can be excluded even when
coefficients have either sign.

\begin{lemma}\label{no-classical-triples}
Let $F$ have a real open $3$-expression and suppose that $|F(\tau)|=O(n^2)$
uniformly for $\tau\in\clsn$. Then every fully dashed $3$-pattern has
coefficient zero in that expression.
\end{lemma}

\begin{proof}
Write $F=R+K$, where
$$
K=\sum_{\pi\in\cls_3}a_\pi(\pi_1\dd\pi_2\dd\pi_3)
$$
and $R$ contains no fully dashed triples. Each pattern in $R$ has at most two
contiguous blocks, so its number of occurrences is uniformly $O(n^2)$.
Consequently $K$ also has this bound.

Fix $\sigma\in\cls_3$ and replace its letters by three increasing blocks of $t$
letters, with their values ordered according to $\sigma$. For a nonempty subset
$J\subseteq\{1,2,3\}$, let $w_J$ be the word retaining just those blocks. In the
alternating sum
$$
\sum_{\varnothing\ne J\subseteq\{1,2,3\}}(-1)^{3-|J|}K(w_J),
$$
every occurrence missing a block cancels, since deleting other blocks preserves
occurrences of fully dashed patterns. The surviving occurrences choose one
letter from each block, so the sum is $a_\sigma t^3$.  Each summand is $O(t^2)$,
forcing $a_\sigma=0$.
\end{proof}

\begin{corollary}\label{signed-three-integrality}
Every Mahonian function having a real open $3$-expression has an integral
open $3$-expression.
\end{corollary}

\begin{proof}
A Mahonian function $F$ satisfies $0\leq F(\tau)\leq\binom n2$ on $\clsn$.
By Lemma~\ref{no-classical-triples} and upgrading the dashed pairs, write
$F=C+G$, where $C$ uses contiguous patterns of length at most three and
$G$ uses one-dash $3$-patterns.

For each path from $\source$ to $\sink$ in $\cld_3$, Lemma~\ref{path-values}
supplies a $4$-permutation $\tau$ realizing its weight sum as the alternating
endpoint difference of $G$.  The corresponding difference of $C$ vanishes, since
no contiguous pattern of length at most three can use both endpoints of
$\tau$. The path sum is therefore
$$
F(\tau)-F(\tau^-)-F(\tau^+)+F(\tau^0),
$$
which is an integer. We now apply the rounding argument in the proof of
Lemma~\ref{onegap}, which uses only the integrality of these path sums, to
obtain an integral expression for $G$. Thus $C=F-G$ is integer-valued.
Successive evaluations on permutations of lengths one, two and three determine
its contiguous coefficients and show that each is an integer.  Combining the two
expressions proves the assertion.
\end{proof}

The coefficients supplied by Corollary~\ref{signed-three-integrality} may be
negative, so the remaining question concerns nonnegativity.  The function $E$
illustrates the need to allow contiguous triples. Its Mahonicity is proved in
Appendix~\ref{app:E-bijection}, and it has a nonnegative integral open
$4$-expression.

\begin{question}
  Does every Mahonian $3$-function having a real open $3$-expression admit a
  nonnegative real expression when anchored patterns and longer patterns are
  allowed? Can such an expression always be chosen integral, and do patterns of
  length at most four suffice?
\end{question}

\begin{question}
Does every Mahonian pattern function having an expression using open
patterns admit a nonnegative expression using open and anchored patterns
of arbitrary length? If so, can its coefficients always be chosen to be
integers?
\end{question}

\begin{question}
What can be said when anchored patterns are also allowed in the original
expression? Does every Mahonian function expressed as a real linear
combination of open and anchored patterns admit a nonnegative expression
using such patterns, possibly of greater length? Can the coefficients
always be chosen to be integers?
\end{question}

By Proposition~\ref{finite-mahonian-family}, an affirmative answer to any of
these existence questions automatically gives a bound depending only on $d$ for
the pattern lengths needed. Indeed, there are only finitely many Mahonian
functions with a $d$-expression, so one can take the maximum of their minimum
representation lengths. This applies separately to nonnegative real and
nonnegative integral representations, whenever the corresponding representations
exist.

\begin{question}
When the representations in the preceding questions exist, can one give an
explicit bound in terms of $d$ for the pattern lengths needed? What is the
smallest possible bound?
\end{question}

These questions concern nonnegative expressions, rather than the separate
question of how many distribution tests prove Mahonicity. The present examples
settle a necessary increase in pattern length, but none rules out a nonnegative
integral expression once anchored patterns and longer patterns are both allowed.

\section*{Acknowledgements}

We are indebted to Bruce Sagan for drawing our attention to the unjustified
claim in the proof of Theorem~6 of~\cite{bsgp}, which motivated the present
investigation.

This paper was written with substantial aid from ChatGPT's Astra model.  We fed
the model our original work on this, which, by rather ad hoc methods, established
partial results towards repairing the proof of Theorem~6
in~\cite{bsgp}.  After several false starts, and much back-and-forth with the
model, Astra came up with the proof of Theorem~\ref{thm-main} and the example in
Section~\ref{sec:endpoints} requiring longer patterns to achieve a
nonnegative expression for a 3-function.  The computational results described in
Section~\ref{sec:computations} were obtained by programs written by Astra,
according to instructions given by us.

\appendix
\section{The remaining functions in the one-dash search}\label{app:signed}

Table~\ref{tab:signed-three-functions} lists the 24 functions remaining in the
one-dash $3$-function search after removing those obtained from functions having
nonnegative open $3$-expressions by the three symmetries.  As in Table~1
of~\cite{bsgp}, we omit the common term $(21)$ from each expression. The numbers
identify the entries in the search records.

All entries are Mahonian, with proof references given in the symmetry table
below. Every entry has a nonnegative integral expression with endpoint
requirements. Twenty use patterns of length at most three, whereas 44, 46, 59
and 61 require length four.  The nonnegative expressions are recorded in the
final subsection of this appendix.

None of the entries admits a nonnegative open expression of any length. The
following table gives witnesses. Deleting an endpoint of $\tau$ and
standardizing gives $\sigma$, yet $F(\sigma)>F(\tau)$, contrary to the
inequality used in the proof of Theorem~\ref{negative}.  The values include the
common term $(21)$.

\begin{center}
\small
\begin{tabular}{@{}lrrrr@{}}
\toprule
Entries & $\sigma$ & $F(\sigma)$ & $\tau$ & $F(\tau)$\\
\midrule
02, 03, 24 & 231 & 2 & 2314 & 1\\
04, 05, 12 & 312 & 2 & 1423 & 1\\
38, 39, 40, 41, 44, 45, 46, 47, 48 & 21 & 1 & 132 & 0\\
51, 52, 53, 54, 58, 59, 60, 61, 62 & 21 & 1 & 213 & 0\\
\bottomrule
\end{tabular}
\end{center}

\begin{table}[p]
\centering
\small
\renewcommand{\arraystretch}{1.05}
\begin{tabular}{@{}rl@{}}
\toprule
No. & Expression, with $(21)$ omitted\\
\midrule
02 & $-(2\dd13) + (21\dd3) + (2\dd31) + (31\dd2) + (3\dd21)$\\[1pt]
03 & $-(2\dd13) + (21\dd3) + (2\dd31) + (31\dd2) + (32\dd1)$\\[1pt]
04 & $\begin{aligned}[t]&-(1\dd23) + (12\dd3) - (2\dd13) + (21\dd3) + (2\dd31)\\&\quad + (31\dd2) + (3\dd21)\end{aligned}$\\[1pt]
05 & $\begin{aligned}[t]&-(1\dd23) + (12\dd3) - (2\dd13) + (21\dd3) + (2\dd31)\\&\quad + (31\dd2) + (32\dd1)\end{aligned}$\\[1pt]
12 & $-(1\dd23) + (12\dd3) + (21\dd3) + (31\dd2) + (3\dd21)$\\[1pt]
24 & $(13\dd2) - (2\dd13) + (21\dd3) + (2\dd31) + (32\dd1)$\\[1pt]
38 & $(12\dd3) - (1\dd32) - (2\dd13) + (21\dd3) + (23\dd1) + 2\cdot(31\dd2)$\\[1pt]
39 & $\begin{aligned}[t]&(12\dd3) - (1\dd32) - (2\dd13) + (21\dd3) + (2\dd31)\\&\quad + (3\dd12) + (31\dd2)\end{aligned}$\\[1pt]
40 & $\begin{aligned}[t]&-(1\dd23) + 2\cdot(12\dd3) - (1\dd32) - (2\dd13) + (21\dd3)\\&\quad + (23\dd1) + 2\cdot(31\dd2)\end{aligned}$\\[1pt]
41 & $\begin{aligned}[t]&-(1\dd23) + 2\cdot(12\dd3) - (1\dd32) - (2\dd13) + (21\dd3)\\&\quad + (2\dd31) + (3\dd12) + (31\dd2)\end{aligned}$\\[1pt]
44 & $(12\dd3) - (1\dd32) + (21\dd3) - (2\dd31) + (23\dd1) + 2\cdot(31\dd2)$\\[1pt]
45 & $(12\dd3) - (1\dd32) + (21\dd3) + (3\dd12) + (31\dd2)$\\[1pt]
46 & $\begin{aligned}[t]&-(1\dd23) + 2\cdot(12\dd3) - (1\dd32) + (21\dd3) - (2\dd31)\\&\quad + (23\dd1) + 2\cdot(31\dd2)\end{aligned}$\\[1pt]
47 & $-(1\dd23) + 2\cdot(12\dd3) - (1\dd32) + (21\dd3) + (3\dd12) + (31\dd2)$\\[1pt]
48 & $-(1\dd23) + 2\cdot(12\dd3) - (1\dd32) - (2\dd13) + 2\cdot(21\dd3) + 2\cdot(31\dd2)$\\[1pt]
51 & $\begin{aligned}[t]&(12\dd3) - (1\dd32) + (13\dd2) - 2\cdot(2\dd13) + (21\dd3)\\&\quad + (2\dd31) + (23\dd1) + (31\dd2)\end{aligned}$\\[1pt]
52 & $\begin{aligned}[t]&(12\dd3) - (1\dd32) + (13\dd2) - 2\cdot(2\dd13) + (21\dd3)\\&\quad + 2\cdot(2\dd31) + (3\dd12)\end{aligned}$\\[1pt]
53 & $(12\dd3) - (2\dd13) + (2\dd31) + (23\dd1) + (31\dd2)$\\[1pt]
54 & $(12\dd3) - (2\dd13) + 2\cdot(2\dd31) + (3\dd12)$\\[1pt]
58 & $\begin{aligned}[t]&(12\dd3) - (1\dd32) + 2\cdot(13\dd2) - 2\cdot(2\dd13) + (21\dd3)\\&\quad + (2\dd31) + (23\dd1)\end{aligned}$\\[1pt]
59 & $\begin{aligned}[t]&(12\dd3) - (1\dd32) + 2\cdot(13\dd2) - 2\cdot(2\dd13) + (21\dd3)\\&\quad + (2\dd31) + (23\dd1) - (3\dd21) + (32\dd1)\end{aligned}$\\[1pt]
60 & $(12\dd3) + (13\dd2) - (2\dd13) + (2\dd31) + (23\dd1)$\\[1pt]
61 & $\begin{aligned}[t]&(12\dd3) + (13\dd2) - (2\dd13) + (2\dd31) + (23\dd1)\\&\quad -(3\dd21) + (32\dd1)\end{aligned}$\\[1pt]
62 & $(12\dd3) + (13\dd2) - 2\cdot(2\dd13) + (21\dd3) + 2\cdot(2\dd31)$\\
\bottomrule
\end{tabular}
\caption{The 24 Mahonian functions outside the symmetry classes obtained from
  nonnegative open $3$-expressions.  The common term $(21)$ is omitted.}
\label{tab:signed-three-functions}
\end{table}

The following table gives all identifications under reversal, complementation,
and complementation of the value. In each row, $F$ is the function in the first
column. Superscripts act on all its patterns, and the bar denotes
complementation of its value. Each row therefore represents one of the ten
classes. Repeated numbers record symmetries of the function itself. No two
different rows are related by these operations.

\begin{center}
\begin{tabular}{rrrrl}
\toprule
$F$ & $F^{rc}$ & $\overline{F^r}$ & $\overline{F^c}$ & Mahonicity\\
\midrule
02 & 05 & 02 & 05 & \cite[Section 8]{fr} ($S_3$)\\
03 & 04 & 04 & 03 & \cite[Section 9]{fr} ($S_4$)\\
12 & 24 & 24 & 12 & \cite[Section 9]{fr} ($S_2$)\\
38 & 54 & 51 & 41 & Proposition~\ref{F38-mahonian}\\
39 & 53 & 53 & 39 & Proposition~\ref{F39-mahonian}\\
40 & 52 & 52 & 40 & Proposition~\ref{F40-F48-mahonian}\\
44 & 61 & 58 & 47 & Section~\ref{sec:endpoints}\\
45 & 60 & 60 & 45 & Proposition~\ref{F45-mahonian}\\
46 & 59 & 59 & 46 & Theorem~\ref{four-necessary}\\
48 & 62 & 62 & 48 & Proposition~\ref{F40-F48-mahonian}\\
\bottomrule
\end{tabular}
\end{center}

The four operations displayed are precisely those generated by the three
symmetries that preserve the values 0 on $12$ and 1 on $21$.  The other four
operations give the opposite values on these two permutations, so cannot
identify further entries in this list.

\subsection*{Nonnegative expressions allowing anchored patterns}

The expressions in Table~\ref{tab:nonnegative-three-expressions} include every
term, so no common $(21)$ is to be added. Each identity can be checked using the
two one-dash identities and the endpoint identities. The computational
supplement records exact certificates.

\begin{table}[htbp]
\centering
\small
\begin{tabular}{rl}
\toprule
Entry & Nonnegative integral $3$-expression\\
\midrule
02 & $(2\dd1]+(21\dd3)+(31\dd2)+(3\dd21)$\\[2pt]
03 & $(2\dd1]+(21\dd3)+(31\dd2)+(32\dd1)$\\[2pt]
04 & $[2\dd1)+(1\dd32)+(2\dd31)+(3\dd21)$\\[2pt]
05 & $[2\dd1)+(1\dd32)+(2\dd31)+(32\dd1)$\\[2pt]
12 & $[2\dd1)+(1\dd32)+(2\dd13)+(3\dd21)$\\[2pt]
24 & $(2\dd1]+(13\dd2)+(21\dd3)+(32\dd1)$\\[2pt]
38 & $[2\dd1)+(1\dd23)+(23\dd1)+(31\dd2)$\\[2pt]
39 & $[2\dd1)+(1\dd23)+(2\dd31)+(3\dd12)$\\[2pt]
40 & $[2\dd1)+(12\dd3)+(23\dd1)+(31\dd2)$\\[2pt]
41 & $[2\dd1)+(12\dd3)+(2\dd31)+(3\dd12)$\\[2pt]
45 & $[2\dd1)+(1\dd23)+(2\dd13)+(3\dd12)$\\[2pt]
47 & $[2\dd1)+(12\dd3)+(2\dd13)+(3\dd12)$\\[2pt]
48 & $[2\dd1)+(12\dd3)+(21\dd3)+(31\dd2)$\\[2pt]
51 & $(2\dd1]+(1\dd23)+(23\dd1)+(31\dd2)$\\[2pt]
52 & $(2\dd1]+(1\dd23)+(2\dd31)+(3\dd12)$\\[2pt]
53 & $(2\dd1]+(12\dd3)+(23\dd1)+(31\dd2)$\\[2pt]
54 & $(2\dd1]+(12\dd3)+(2\dd31)+(3\dd12)$\\[2pt]
58 & $(2\dd1]+(1\dd23)+(13\dd2)+(23\dd1)$\\[2pt]
60 & $(2\dd1]+(12\dd3)+(13\dd2)+(23\dd1)$\\[2pt]
62 & $(2\dd1]+(1\dd23)+(1\dd32)+(2\dd31)$\\[2pt]
\bottomrule
\end{tabular}
\caption{Nonnegative integral $3$-expressions allowing anchored patterns for
  twenty of the entries in Appendix~\ref{app:signed}.}
\label{tab:nonnegative-three-expressions}
\end{table}

For the remaining entries, with $Q$ as in~\eqref{common-Q},
$$
F_{44}=[2\dd1)+(1\dd23)+Q,\qquad
F_{46}=[2\dd1)+(12\dd3)+Q.
$$
Their reverse complements give $F_{61}$ and $F_{59}$. The exact impossibility
certificates exclude nonnegative real $3$-expressions for all four entries, even
when anchored patterns are allowed. Lemmas~\ref{six-value-obstruction}
and~\ref{five-value-obstruction} give short certificates for 46 and 44,
respectively. Reverse complementation handles the other two.

\clearpage
\section{A pattern expression for the statistic $\baj$}
\label{app:baj}

For $\tau\in\clsn$, the statistic $\baj$ is defined by
$$
\baj(\tau)=\sum_{\substack{1\leq i<n\\\tau_i>\tau_{i+1}}}i(n-i).
$$
It occurs in the symmetric-group specialization of the generating function of
Stembridge and Waugh~\cite{sw}, for which Zabrocki~\cite{zabrocki} gave a
bijective proof. We express $\baj$ as a nonnegative integral combination of open
patterns of length at most four.

\begin{proposition}\label{prop:baj-pattern-expression}
As a pattern function,
$$
\begin{aligned}
  \baj={}&(21)+(1\dd32)+(2\dd31)+(3\dd21)\\
  &{}+(21\dd3)+(31\dd2)+(32\dd1)\\
  &{}+\sum_{\substack{\pi\in \cls_4\\\pi_2>\pi_3}} (\pi_1\dd\pi_2\pi_3\dd\pi_4).
\end{aligned}
$$
The last sum consists of the twelve open $4$-patterns of the form
$(a\dd bc\dd d)$, where $b>c$.  Every coefficient in the expression is one.
\end{proposition}

\begin{proof}
Fix a descent at position $i$ of an $n$-permutation $\tau$.
Its weight $i(n-i)$ counts the choices of two positions $a,b$ satisfying
$1\leq a\leq i$ and $i+1\leq b\leq n$. We partition these choices
according to whether $a=i$ and whether $b=i+1$.

If $a=i$ and $b=i+1$, the selected letters are just the adjacent descent
$\tau_i\tau_{i+1}$, counted by $(21)$.

If $a<i$ and $b=i+1$, the selected letters are $\tau_a\tau_i\tau_{i+1}$. Their
last two letters form an adjacent descent, so their relative order is one of
$132$, $231$ and $321$.  These choices are counted by
$$
(1\dd32)+(2\dd31)+(3\dd21).
$$

If $a=i$ and $b>i+1$, the selected letters are $\tau_i\tau_{i+1}\tau_b$. Their
first two letters form an adjacent descent, so these choices are counted by
$$
(21\dd3)+(31\dd2)+(32\dd1).
$$

Finally, if $a<i$ and $b>i+1$, the four selected letters are
$\tau_a\tau_i\tau_{i+1}\tau_b$. Their middle two letters are adjacent and
decreasing. Their relative order is therefore a unique $\pi\in \cls_4$ with
$\pi_2>\pi_3$, and this choice is counted by
$(\pi_1\dd\pi_2\pi_3\dd\pi_4)$. Exactly twelve permutations in $\cls_4$ satisfy
this inequality.

Conversely, every occurrence of a displayed pattern uniquely determines the
adjacent descent and the choice of $a,b$ in the corresponding case.  Thus every
contribution to $i(n-i)$ is counted exactly once. Summing over the descents
proves the identity.
\end{proof}

Since each position is a descent with probability $1/2$, the mean of $\baj$
grows cubically in $n$, because of its 2-dash 4-patterns. The statistic
$\baj-\inv$ in~\cite{sw,zabrocki} is also a pattern function, obtained by
subtracting $(2\dd1)$ from the expression above. Its mean likewise grows
cubically, since the mean of $\inv$ grows only quadratically.

\section{A bijection proving the Mahonicity of $E$}
\label{app:E-bijection}

Recall the function
$$
E=(2\dd1)+(312)-(321).
$$
The bijection scans consecutive triples from right to left, interchanging the
last two entries whenever the first entry is the largest. In terms of relative
orders, this interchanges $312$ and $321$.

\begin{theorem}\label{thm:E-bijection}
For $\tau\in \clsn$, construct $\Phi(\tau)$ by inspecting the triples
starting at positions $n-2,n-3,\ldots,1$, in that order. At each step,
interchange the entries at positions $i+1$ and $i+2$ if the current entry
at position $i$ is larger than both of them. Then $\Phi$ is a bijection
of $\clsn$ satisfying
$
\inv(\Phi(\tau))=E(\tau).
$
Consequently, $E$ is Mahonian.
\end{theorem}

\begin{proof}
For $n<3$, the map $\Phi$ is the identity and $E=\inv$, so assume
$n\ge3$. Let~$T_i$ denote the operation on the triple starting at
position $i$, including leaving the permutation unchanged when the
first entry of that triple is not the largest. Each~$T_i$ is an
involution, since interchanging the last two entries preserves the
condition that the first is the largest. Hence $\Phi$ is a bijection.
Its inverse applies the same operations in the reverse order, scanning
from left to right.

For each starting position $i$, define
$$
c_i(\tau)=
\begin{cases}
  1,&\text{if the triple starting at $i$ has relative order $312$},\\
 -1,&\text{if it has relative order $321$},\\
  0,&\text{otherwise}.
\end{cases}
$$
Interchanging two adjacent entries changes the inversion number by $1$ when they
ascend and by $-1$ when they descend. Therefore
$$
\inv(T_i\tau)-\inv(\tau)=c_i(\tau).
$$
We show that every operation $T_j$ with $j>i$ preserves $c_i$. This will imply
that, when the scan reaches position $i$, the value of $c_i$ is still its value
in the original permutation.

If $j\ge i+2$, the operation $T_j$ leaves all three entries at positions
$i,i+1,i+2$ unchanged. It remains to consider $j=i+1$, when this is a valid
starting position. Write the current entries at positions $i,i+1,i+2,i+3$ as
$a,b,c,d$. If $T_{i+1}$ makes an interchange, then $b>c,d$, and the triple
starting at $i$ changes from $abc$ to $abd$.  If $a>b$, both triples have
relative order $321$, so both contribute $-1$ to $c_i$. If $a<b$, neither triple
has its largest entry first, so both contribute $0$. Thus $T_{i+1}$ also
preserves~$c_i$.

It follows that the change in inversion number at the step starting at $i$ is
exactly $c_i(\tau)$ for the original permutation $\tau$.  Summing over the steps
gives
$$
\inv(\Phi(\tau)) =\inv(\tau)+\sum_{i=1}^{n-2}c_i(\tau)
=\inv(\tau)+(312)(\tau)-(321)(\tau) =E(\tau).
$$
The bijectivity of $\Phi$ now shows that $E$ is Mahonian.
\end{proof}

\end{document}